\documentclass{birkau}
\usepackage[T1]{fontenc}
\usepackage[utf8]{inputenc}
\usepackage{amsmath,amssymb,url,graphicx}
\usepackage{enumitem}
\newcommand*\sigmac{\IfFileExists{sigma.eps}{\includegraphics[width=.8em]{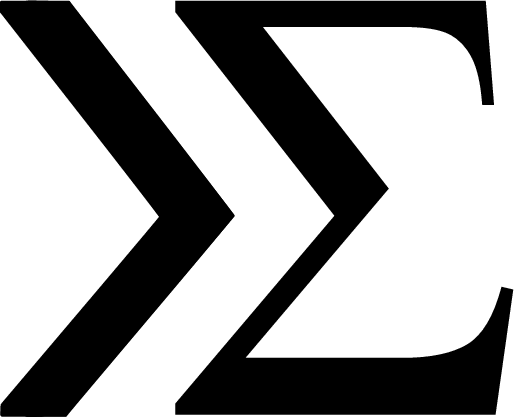}}{\Sigma}}
\numberwithin{equation}{section}
\theoremstyle{plain}
\newtheorem{theorem}{Theorem}[section]
\newtheorem{lemma}[theorem]{Lemma}
\newtheorem{proposition}[theorem]{Proposition}
\newtheorem{corollary}[theorem]{Corollary}

\theoremstyle{definition}
\newtheorem{definition}[theorem]{Definition}
\newtheorem{notation}[theorem]{Notation}

\newtheorem{axiom}[theorem]{Axiom}
\newtheorem{example}[theorem]{Example}

\usepackage{hyperref}
\usepackage[nameinlink,noabbrev]{cleveref}

\crefname{theorem}{}{}
\Crefname{theorem}{}{}
\crefformat{theorem}{#2#1#3}    % linked theorem number

\crefformat{equation}{(#2#1#3)}

\newcommand{\Sg}{\Sigma_s}
\newcommand{\Dg}{\mathcal{D}}
\newcommand{\GG}{\mathcal{G}}
\newcommand{\msabs}[1]{\left|#1\right|}
\newcommand{\msnorm}[1]{\left\|#1\right\|}
\newcommand{\ms}[2]{{}^{#1}#2}
\newcommand{\zz}{\ms{0}{0}}
\begin{document}
\title[Evaluating Dot Products in Multisign Vector Spaces]{Evaluating Dot Products in Multisign Vector Spaces}
\author[S. Aliaga-Rojas]{Sebastián Aliaga-Rojas}
\address{Departamento de Ingeniería Informática\\Facultad de Ingeniería\\ Universidad de Santiago de Chile\\Av. Alameda Libertador Bernardo O'Higgins 3363\\Estación Central\\Santiago\\Región Metropolitana\\Chile}
\email{sebastian.aliaga.r@usach.cl}

\author[M. Inostroza-Ponta]{Mario Inostroza-Ponta}
\address{Departamento de Ingeniería Informática\\Facultad de Ingeniería\\ Universidad de Santiago de Chile\\Av. Alameda Libertador Bernardo O'Higgins 3363\\Estación Central\\Santiago\\Región Metropolitana\\Chile}
\email{mario.inostroza@usach.cl}

\subjclass{Primary 51F20; Secondary 08A05, 20N02, 65G20.}
\keywords{multisign algebra, dot product, nonassociative addition, metric geometry, orthogonality, dimensional reduction, Givens rotations, exact arithmetic}
\begin{abstract}
The classical dot product relates relative orientation to norms and distance. When a coordinate admits more than two signs, this relationship breaks down: metric polarization cannot distinguish certain oriented-orthogonal configurations from oriented-opposite ones, while oriented products depend on grouping. How can we distinguish these geometric relations while preserving norms and distance? We address this problem within Multisign Algebra,
whose vector spaces with real magnitudes are finite
products of metric spiders with $s \geq 2$ cyclically
labelled branches. Using sign division and magnitude multiplication, we verify three two-coordinate geometric axioms and establish necessary and sufficient conditions for lossless grouping and geometric admissibility. We prove the existence of conservative two-coordinate representations for every pair in at least two coordinates and construct direct and successive reductions. For $s>2$, negative metric polarization excludes precisely the nonzero neutral values from the attainable spectrum, whereas nonnegative polarization determines a unique admissible product. For $s>2$ and at least three coordinates, we prove that no scalar selector universally satisfies both conjugation equivariance and simultaneous permutation invariance. We develop a contribution-based selector that returns sets when a compatible scalar choice is impossible within this model. All 18,027 test pairs pass the conservation and selection symmetry checks. Among 18,000 stratified pairs, the selector returns singletons in 99.82\% of cases and retains the canonical product in 99.69\%. A nine-method benchmark comprising 1,620 timings yields a median of 188 ms for constructive selection with reconstruction at $10^5$ coordinates. These results establish a framework for studying relative orientation while preserving pairwise multisign geometry.
\end{abstract}
\maketitle

\section{Introduction}\label{sec:intro}
In Euclidean space, the dot product and the norms determine the distance between two vectors. A common orthogonal transformation places any pair in a subspace of dimension at most two and preserves these quantities. How can we preserve this geometric information when a coordinate admits more than two signs?

In Multisign Algebra \cite{AliagaRojas2025}, a nonzero number consists of a sign and a positive magnitude. Addition combines magnitudes of equal signs and cancels magnitudes of different signs. Basrak \cite{Basrak2010} studies the real-magnitude operation on metric spiders, whose geometry Sturm \cite{Sturm2003} describes. Two signs recover real arithmetic; more than two introduce multiple additive inverses and grouping-dependent sums.

We can generalize the real dot product by assigning positive contributions to equal signs and negative contributions to different signs. Together with the norms, this score determines the distance, but treats all sign mismatches alike. Consider two-coordinate vectors whose corresponding magnitudes coincide and are positive, but whose corresponding signs differ. If their relative signs coincide, the vectors are oriented opposites; if the relative signs differ and the elementary magnitudes coincide, they are oriented-orthogonal. Both cases attain the same negative extreme of the naive product. To distinguish them, we divide the sign of the second component by that of the first and multiply their magnitudes. The first vector provides the reference for relative orientation.

We first formulate geometric axioms for the unique two-coordinate product. To extend the construction to arbitrary dimension, we study simultaneous coordinate permutations and Givens-type reductions \cite{GolubVanLoan2013}, then construct a conservative reduction by redistributing magnitudes. Our criteria are recovery of the real case, relative orientation, permutation invariance, conjugation, conservation of norms and distance, and computational feasibility. We also examine scalar covariance and additivity.

\begin{quote}
\textbf{Research question.} Which attainable oriented products admit a two-coordinate representation preserving both norms and the mutual distance, and when can one such product be selected compatibly with the required symmetries?
\end{quote}
Our contributions are as follows:
\begin{enumerate}
\item We verify three two-coordinate geometric axioms using relative-sign division, distinguish oriented orthogonality from metric opposition, and characterize alignment and the orthogonal capacity of multisign spaces in two coordinates.
\item We establish a necessary and sufficient condition for lossless aggregation into a prescribed maximum number of contributions, and quantify the distance contraction of Givens-type reductions.
\item We characterize admissible products, prove nonemptiness for every pair in at least two coordinates, and construct direct and successive reductions preserving both norms, distance and an attainable product.
\item We prove an obstruction to universal conjugation-equivariant scalar selection and establish an exact criterion for conjugation-compatible selection based on the contribution multiset. We define a certified procedure that returns a scalar when possible and a set when structural ambiguity is established. Our computational implementation reports an unresolved status only when the search exceeds its prescribed limits.
\item We compare the guarantees and computational costs of the full and admissible spectra, the symmetry-aware selector and the alternative products using exact certificates, independent enumeration, numerical reconstruction and paired benchmarks.
\end{enumerate}

\section{Background and mathematical scope}\label{sec:background}
\paragraph{Branched metric geometry.}
We use the $s$-spider metric of Sturm \cite[Example 3.2]{Sturm2003}. Its finite $\ell_2$-product is a complete CAT(0) space, by the product construction for spaces of nonpositive curvature \cite{Sturm2003}. Basrak \cite{Basrak2010} studies the corresponding addition on metric trees in the context of inductive means. Related stratified geometries arise in phylogenetic tree spaces, which glue Euclidean orthants along faces \cite{Billera2001}, and in the analysis of means on open books \cite{Hotz2013}. We use this established branch geometry but equip its branches with cyclic sign labels to express relative orientation.

\paragraph{Metric polarization and orthogonality.}
Quasilinearization associates a real-valued pairing with a metric \cite{BergNikolaev2008}; our metric polarization is its specialization to two segments with a common origin. Di Marino et al.~\cite[Proposition 2.11]{DiMarino2021} also use a real-valued polarization on tangent cones of CAT($\kappa$) spaces, together with a midpoint-based addition that need not be associative. On a scalar spider, radial dilation of the geodesic midpoint by a factor of two yields exactly the addition in Definition~\ref{def:operations}: the midpoint lies on the common branch at magnitude $(p+q)/2$, or on the longer branch at magnitude $|p-q|/2$ for distinct branches. These constructions do not require a classical vector-space inner product. In particular, Schoenberg's criterion for isometric Hilbert embeddability \cite{Schoenberg1938} distinguishes metric polarization from a positive-semidefinite kernel. Other extensions of orthogonality include Birkhoff--James orthogonality in normed linear spaces \cite{James1947}, its geodesic counterpart and relation to non-expansive projections \cite{Kell2020}, and abstract orthogonality spaces (orthosets) \cite{Vetterlein2022}. Our oriented relation instead uses cancellation between relative signs. We use the term metric orthogonality below specifically for zero origin-based polarization, not as a claim of equivalence with every geodesic notion of orthogonality.

\paragraph{Generalized algebraic products.}
Sign and phase hyperfields use associative multivalued addition \cite{Viro2010}. Matroids over tracts employ involutions and formal sums of component products, with orthogonality defined by membership in a specified null set \cite{BakerBowler2019,Anderson2019}. These pairings provide a comparison with our conjugated component products and existential zero membership; we conjugate the first input. Complex matroids likewise use phase data \cite{AndersonDelucchi2012}; for the correction to their Theorem A, see \cite[Appendix A]{BakerBowler2019}. Hyperinner products on weak hypervector spaces use essential-point selections to define field-valued pairings \cite{TaghaviEtAl2014,TaghaviHosseinzadeh2017}, while hypernorms on spaces over valued hyperfields can induce metrics through multivalued differences under an additional separation condition \cite[Remark 3.11]{Pallavi2024}. In contrast, our binary addition and scalar multiplication are single-valued, and addition is nonassociative for $s>2$. Grouping these deterministic operations yields multiple products without assuming hyperaddition, a tract null set or hypervector-space axioms. We retain real magnitudes and the branch metric, without ruling out alternative hyperstructure representations.

\paragraph{Nonassociative aggregation.}
Associative spectra count distinct term operations induced by binary bracketings \cite{CsakanyWaldhauser2000}. Associative-commutative spectra additionally allow permutations of the variables \cite{HuangLehtonen2023}. Our grouping spectrum uses the same kinds of expressions but records their distinct values at a fixed multiset of contributions, rather than counting distinct functions on all inputs. At unit magnitudes, a sequential fold resembles the candidate and counter updates of Boyer--Moore majority voting \cite{BoyerMoore1991}; deletion-order dependence also occurs in the reduced bags of Misra and Gries \cite{MisraGries1982}. We study weighted cancellation across arbitrary binary trees, not frequency estimation, and impose an additional metric conservation requirement.

\paragraph{Conservation and symmetry.}
Classical Givens rotations eliminate coordinates using orthogonal or unitary transformations \cite{GolubVanLoan2013,Bindel2002}. Our reduction is instead pair-dependent: it must preserve both norms, the mutual distance and an attainable oriented product, without requiring a common linear isometry. Selection under symmetry presents a separate problem. Dym et al.~\cite{Dym2024} establish topological obstructions to continuous canonicalization and study equivariant frames. Our obstruction concerns a discrete involution and the absence of a conjugation-fixed admissible value, without a continuity requirement.

\paragraph{Scope of this work.}
Multisign Algebra allows more general magnitude structures \cite{AliagaRojas2025}. Here we restrict magnitudes to nonnegative real numbers and signs to a cyclic group. The problem is to connect algebraic attainability under nonassociative aggregation with geometric admissibility in two coordinates, and then determine when a symmetry-compatible scalar choice exists. The cited works provide foundations for the metric, algebraic, and computational components of our study; our results address their interaction under the specified constraints. We use the term \emph{oriented dot product} without assuming bilinearity or a classical inner-product space.

\section{Preliminaries}\label{sec:prelim}
\begin{notation}
Throughout, $s\geq2$ and $k\geq1$ are integers. We use nonnegative real magnitudes and the multisign vector space $\Sg^k$. Let $C_s=\{1,\ldots,s\}$ be the cyclic sign group, with neutral element $1$ and sign operations
\begin{align}
 d\cdot e&=1+\bigl(((d-1)+(e-1))\bmod s\bigr),\\
 e/d&=1+\bigl(((e-1)-(d-1))\bmod s\bigr).
\end{align}
The multisign set $\Sg$ consists of $\zz$ and elements $\ms{d}{p}$ with $d\in C_s$ and $p>0$. We write $0$ for $\zz$ and identify any expression with zero magnitude with $0$. For nonzero elements, $\msabs{\ms{d}{p}}=p$ and $\overline{\ms{d}{p}}=\ms{d^{-1}}{p}$; conjugation fixes zero and $|0|=0$. We apply scalar multiplication and binary addition coordinatewise to vectors, and conjugation and scalar multiplication elementwise to sets.
\end{notation}

\begin{definition}[Multisign operations]\label{def:operations}
For $p,q>0$, multiplication is $\ms{d}{p}\otimes\ms{e}{q}=\ms{d\cdot e}{(pq)}$ and addition is
\begin{equation}
 \ms{d}{p}\oplus\ms{e}{q}=
 \begin{cases}
 \ms{d}{(p+q)},&d=e,\\
 \ms{d}{(p-q)},&d\ne e,\ p>q,\\
 \ms{e}{(q-p)},&d\ne e,\ q>p,\\
 0,&d\ne e,\ p=q.
 \end{cases}
\end{equation}
Zero is the additive identity and multiplicative absorbing element. Multiplication by a nonzero scalar permutes the branches and scales magnitudes by a positive factor. It satisfies $\lambda\otimes(x\oplus y)=(\lambda\otimes x)\oplus(\lambda\otimes y)$, and conjugation satisfies $\overline{x\oplus y}=\bar x\oplus\bar y$. Both identities follow directly from preservation of sign equality and, for scalar multiplication, common positive scaling of magnitudes. For two signs the map $\ms{1}{p}\mapsto p$, $\ms{2}{p}\mapsto-p$ is an isomorphism to $\mathbb R$.
\end{definition}
The operation $\oplus$ is commutative and associative on any two branches together with the origin, since they identify with the two halves of the real line. With three distinct unit signs, the first two operands cancel and leave the third. The remaining sign therefore depends on the grouping, so associativity fails in general.

\begin{definition}[Product-spider geometry]\label{def:metric}
For two multisign numbers, define the branch distance
\begin{equation}
 \rho(\ms{d}{p},\ms{e}{q})=
 \begin{cases}|p-q|,&d=e,\\p+q,&d\ne e,\end{cases}
 \qquad \rho(0,x)=\rho(x,0)=|x|.
\end{equation}
For $u,v\in\Sg^k$, use the norm and distance
\begin{equation}\label{eq:metric}
 \msnorm{u}^2=\sum_{i=1}^k |u_i|^2,\qquad
 d_\Sigma(u,v)^2=\sum_{i=1}^k\rho(u_i,v_i)^2.
\end{equation}
Here $\msnorm{u}=d_\Sigma(u,0)$ is the distance to the origin, called the norm in this paper; $d_\Sigma$ is the $\ell_2$ product metric. This terminology does not assume a normed linear space.
\end{definition}
A scalar multisign space is a metric tree with $s$ rays meeting at the origin. The distance in \eqref{eq:metric} is a metric by the coordinate triangle inequalities and Minkowski's inequality. By the spider and product constructions in \cite{Sturm2003}, $(\Sg^k,d_\Sigma)$ is complete and CAT(0). This distance requires no assignment of angles to the rays. Although arbitrary permutations of the sign labels are isometries of a single branch space, the oriented product defined below also uses the cyclic group structure of the signs.

\begin{definition}[Oriented contributions and metric polarization]\label{def:contribution}
Write $p_i=|u_i|$ and $q_i=|v_i|$ for all coordinates, and $u_i=\ms{d_i}{p_i}$ and $v_i=\ms{e_i}{q_i}$ whenever the respective magnitudes are positive. Define
\begin{equation}\label{eq:elementary}
 a_i=\overline{u_i}\otimes v_i=\begin{cases}\ms{e_i/d_i}{(p_iq_i)},&p_iq_i>0,\\0,&p_iq_i=0,\end{cases}
\end{equation}
where the second case uses the absorbing zero. Let
\begin{equation}\label{eq:phi}
 \phi(\ms{d}{p})=\begin{cases}p,&d=1,\\-p,&d\ne1,\end{cases}\qquad\phi(0)=0.
\end{equation}
We write $R=\msnorm{u}^2$, $Q=\msnorm{v}^2$ and
\begin{equation}\label{eq:M}
 M=\sum_i\phi(a_i)=\frac{R+Q-d_\Sigma(u,v)^2}{2}.
\end{equation}
\end{definition}
In \eqref{eq:elementary}, sign division gives $e_i/d_i$ and magnitude multiplication gives $p_iq_i$. Equal signs yield the neutral sign $1$; a common cyclic shift leaves the quotient unchanged. Exchanging the vectors inverts the quotient and preserves the magnitude. Thus the elementary product measures the sign of the second vector relative to the first. For $s=2$, division and multiplication of signs coincide; for $s>2$, division retains this reference-frame interpretation.

Expanding the squared distances gives \eqref{eq:M}. We call $M$ the \emph{naive dot product} when it is used as an oriented product: it replaces every nonneutral relative sign by the same negative contribution. It is the only real number satisfying $d_\Sigma^2=R+Q-2M$, and it satisfies $|M|\leq\sum_i p_iq_i\leq\sqrt{RQ}$. For $s>2$, its role is metric polarization rather than a positive-semidefinite inner-product kernel. Consider three different unit rays in a single coordinate: the corresponding Gram matrix has diagonal entries $1$ and off-diagonal entries $-1$. The all-ones vector is an eigenvector with eigenvalue $-1$. Any isometric Hilbert embedding, after translating the image of the origin to zero, would have this same Gram matrix by polarization, which is impossible. Thus, consistently with the Hilbert-embeddability criterion of Schoenberg \cite{Schoenberg1938}, for $s>2$ and $k\geq1$ this metric space admits no isometric embedding into a real Hilbert space.

\begin{definition}[Grouping spectrum]\label{def:spectrum}
A trajectory $T$ is a full binary tree with the $k$ labelled coordinate contributions as leaves, allowing arbitrary leaf permutations. Denote by $D_T(u,v)$ its evaluation by $\oplus$. Define
\begin{equation}\label{eq:spectrum}
 \Dg_s(u,v)=\{D_T(u,v):T\text{ is a full binary grouping of the labelled leaves}\}.
\end{equation}
Every grouping uses each coordinate exactly once; the single-leaf tree is included for $k=1$. Section~\ref{sec:admissible} introduces geometric restrictions. Since there are finitely many binary trees on a finite set of leaves, the spectrum is finite and nonempty. Permuting the same coordinates in both vectors changes neither the multiset of contributions nor the spectrum. We may omit zero contributions; a multiset containing only zeros yields zero.
\end{definition}
Unlike the associative-commutative spectrum of term operations \cite{HuangLehtonen2023}, $\Dg_s(u,v)$ is a set of values for a fixed input. A sequential fold accumulates one contribution at a time, whereas a binary tree can combine independently evaluated groups. Example~\ref{ex:comb} distinguishes their attainable products.

\begin{proposition}[Basic invariants and bounds]\label{prop:basic}
For every trajectory $T$,
\begin{equation}\label{eq:bound}
 \max\{0,2\max_i |a_i|-\sum_i|a_i|\}\leq |D_T(u,v)|\leq\sum_i|a_i|\leq\sqrt{RQ}.
\end{equation}
The full spectrum obeys $\Dg_s(v,u)=\overline{\Dg_s(u,v)}$ and is invariant under common sign shifts of each coordinate. For $u=v$ it is the singleton $\{\ms{1}{R}\}$ (interpreted as $\{0\}$ if $R=0$). For $s=2$ it consists of the real dot product. For nonzero multisign scalars $\alpha,\beta$ it obeys
\begin{equation}\label{eq:covariance}
 \Dg_s(\alpha\otimes u,\beta\otimes v)=\overline\alpha\otimes\beta\otimes\Dg_s(u,v).
\end{equation}
\end{proposition}
\begin{proof}
The triangle and reverse triangle inequalities for the magnitude follow from the definition of a binary sum. Repeating the triangle inequality at each node yields the upper bound. To obtain the lower bound, take a leaf $a_i$ and follow its path to the root. At every node, the reverse triangle inequality bounds the new magnitude below by the previous magnitude minus that of the other subtree. The sum of those subtree magnitudes is at most $\sum_{j\ne i}|a_j|$. Maximizing over $i$ and using the nonnegativity of the magnitude gives the lower bound, while Cauchy--Schwarz applied to the magnitudes gives the last inequality of \eqref{eq:bound}. Reversing the order of the vectors conjugates each contribution. Multiplying the two components of a coordinate by a common unit sign leaves its contribution unchanged. Both operations commute with the evaluation of a tree. In a self-product all nonzero contributions are neutral. If $s=2$, the operation is equivalent to real addition. Finally, multiplying the vectors by $\alpha$ and $\beta$ multiplies every contribution by $\overline\alpha\otimes\beta$. Since multiplication by this scalar commutes with each binary sum, it also commutes with the evaluation of each tree.
\end{proof}

Metric polarization determines distance given the norms, while the grouping spectrum records attainable oriented values. We next connect these quantities in two coordinates.

\section{Two-coordinate oriented geometry}\label{sec:2d}
In two coordinates define $D_2(u,v)=a_1\oplus a_2$ for all pairs, using the contributions in Definition~\ref{def:contribution}. The product is unique because there is only one binary grouping, up to commutativity. For $u=(\ms{a}{p},\ms{b}{q})$ and $v=(\ms{c}{r},\ms{d}{t})$ with positive magnitudes,
\begin{equation}\label{eq:D2}
 D_2(u,v)=\ms{c/a}{(pr)}\oplus\ms{d/b}{(qt)}.
\end{equation}
If the relative signs coincide, the magnitude of the product is $pr+qt$; if they differ, it is $|pr-qt|$. The product thus depends on equality of relative signs, not merely on componentwise sign matches.

\begin{definition}[Oriented relations]\label{def:relations}
For nonzero vectors in any common dimension $k$, call $u,v$ aligned if $v=\lambda\otimes u$ for a nonzero multisign scalar $\lambda$. Call them opposite at equal norm if $v=\ms{h}{1}\otimes u$ with $h\in C_s\setminus\{1\}$. Call two-coordinate vectors oriented-orthogonal when $D_2(u,v)=0$. For convenience we extend the zero-product relation to pairs containing the zero vector; capacity and opposition statements concern nonzero vectors only. These definitions specify oriented relations in the labelled branch geometry.
\end{definition}
We adopt three geometric axioms for nonzero vectors in $\Sg^2$. The first two concern opposition under scalar action; the third relates opposition to orthogonality. Here opposition means equal-norm oriented opposition and perpendicularity means oriented orthogonality. The metric alone does not impose these requirements, nor do they characterize a unique product.
\begin{axiom}[Multiplicity of opposites]\label{ax:opposites}
For each nonzero vector $u$, there are exactly $s-1$ opposite vectors of the same norm.
\end{axiom}
\begin{axiom}[Mutual opposition]\label{ax:mutual}
Two distinct equal-norm opposites of a vector are opposites of each other.
\end{axiom}
\begin{axiom}[Preservation of perpendicularity]\label{ax:perp}
If $v$ is an equal-norm opposite of $u$, a vector $w$ is perpendicular to $u$ if and only if it is perpendicular to $v$.
\end{axiom}

\begin{example}[Naive dot product and relative orientation]\label{ex:naive}
Consider $s=3$ and the vectors $u=(\ms{1}{1},\ms{1}{1})$, $v=(\ms{2}{1},\ms{2}{1})$ and $w=(\ms{2}{1},\ms{3}{1})$. Relative to $u$, both $v$ and $w$ have different signs in their two coordinates. Hence $M(u,v)=M(u,w)=-2$, with the same norms and the same distance from $u$. However, the two relative signs coincide for the pair $(u,v)$ and differ for $(u,w)$. The naive product therefore assigns both pairs the value $-\msnorm{u}\msnorm{v}$, the real-dot-product criterion for opposition. In contrast,
\[
 D_2(u,v)=\ms{2/1}{1}\oplus\ms{2/1}{1}=\ms{2}{2},\qquad
 D_2(u,w)=\ms{2/1}{1}\oplus\ms{3/1}{1}=0.
\]
Thus $v$ is an oriented opposite of $u$, whereas $w$ is oriented-orthogonal to $u$. Sign division distinguishes these relations even when the two pairs have identical norms and distance.
\end{example}

\begin{theorem}[Alignment and equal-norm opposition]\label{thm:align}
Let $u,v\in\Sg^k$ be nonzero. For any trajectory $T$, equality $|D_T(u,v)|=\msnorm{u}\msnorm{v}$ holds if and only if they are aligned. In the equality case every trajectory gives the same relative sign, namely the sign of the scalar relating the vectors. Every nonzero vector has exactly $s-1$ equal-norm opposite vectors. If $v,w$ are distinct equal-norm opposites of $u$, they are equal-norm opposites of each other.
\end{theorem}
\begin{proof}
Equality in \eqref{eq:bound} requires proportional magnitude vectors by Cauchy--Schwarz. Equality in the first upper bound requires that no internal node combine different nonzero signs: such a combination strictly reduces the sum of the operand magnitudes and no later node can recover it. Consequently all nonzero leaves must have the same relative sign. Together these conditions are exactly $v=\lambda\otimes u$. The converse follows immediately. Unit scalar multiplication by the $s$ signs gives $s$ distinct images of $u$, including $u$ itself, verifying Axiom~\ref{ax:opposites}. For distinct images $v=\alpha\otimes u$ and $w=\beta\otimes u$, the relating unit scalar has sign $\beta/\alpha\ne1$, verifying Axiom~\ref{ax:mutual}.
\end{proof}
Let us now consider opposition from the point of view of the metric. The condition $d_\Sigma(u,v)=\msnorm{u}+\msnorm{v}$ is equivalent to $M=-\sqrt{RQ}$. Equality requires proportional magnitudes and different signs at every nonzero coordinate. If $u$ has $m$ nonzero coordinates, the number of equal-norm metric antipodes is $(s-1)^m$. This differs from the $s-1$ opposites defined by a common relative sign. Both counts coincide when there are two signs or just one active coordinate.

\begin{figure}[htbp]
 \centering
 \includegraphics[width=.78\linewidth]{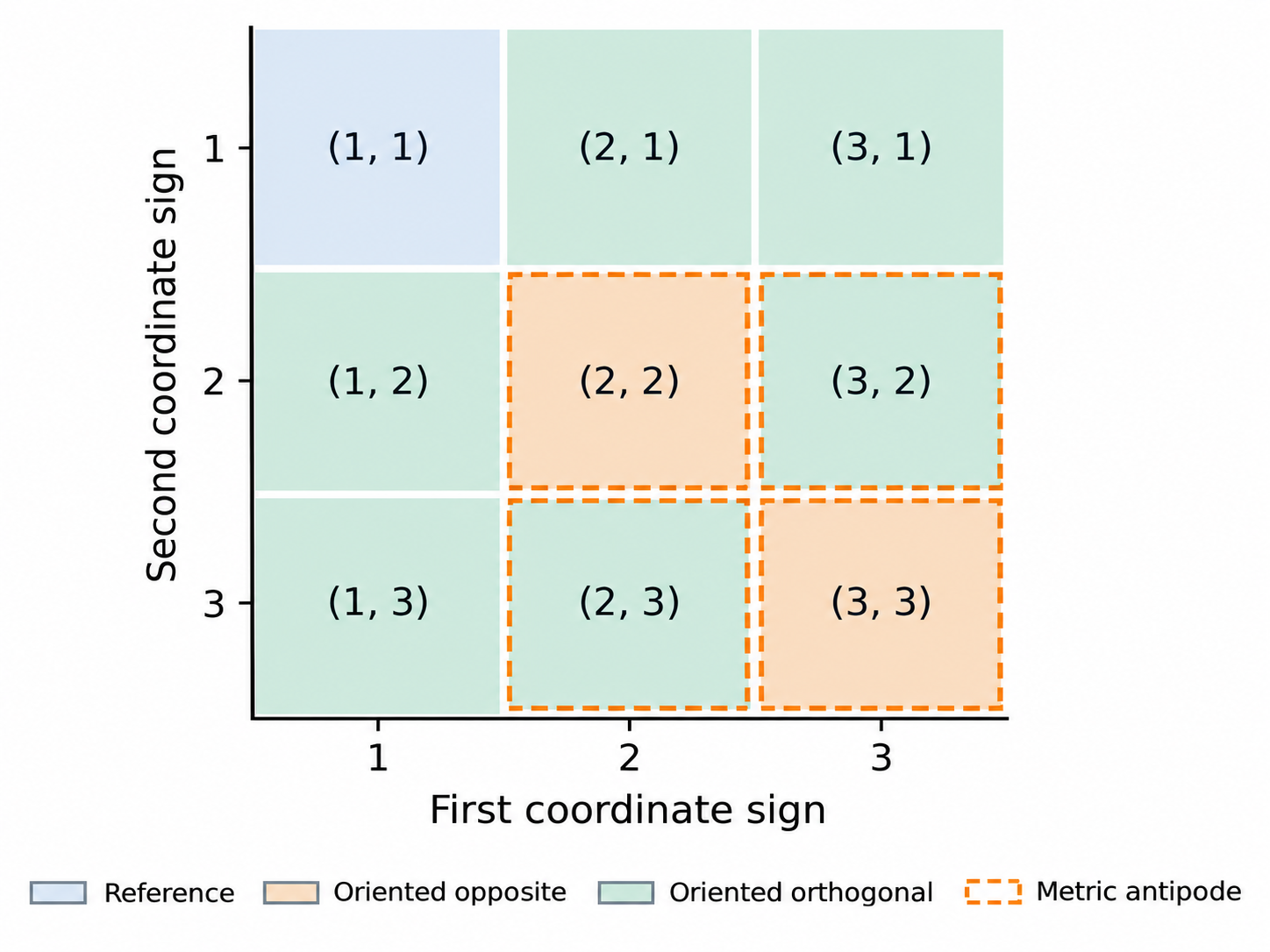}
 \caption{Diagonal two-coordinate relations for $s=3$
and reference $(\ms{1}{1},\ms{1}{1})$.
The six oriented-orthogonal diagonals include two
metric antipodes. The dashed boundary encloses all
four metric antipodes, of which only two are oriented
opposites. Coordinate labels represent discrete
signs rather than Euclidean angles.}\label{fig:classes}
\end{figure}

\begin{theorem}[Two-coordinate orthogonality and its cardinality]
\label{thm:orth2}
Let $u=({}^{a}p,{}^{b}q)$ and
$v=({}^{c}r,{}^{d}t)$ be multisign vectors in $\Sg^2$.
If $p,q,r,t>0$, then $D_2(u,v)=0$ if and only if
$pr=qt$ and $c/a\ne d/b$.
If, additionally, $\msnorm{u}=\msnorm{v}$,
then necessarily $r=q$ and $t=p$.

For any fixed nonzero $u\in\Sg^2$, there are
exactly $s$ equal-norm oriented-orthogonal vectors
if $u$ lies on an axis, and $s(s-1)$ if both its
coordinates are nonzero.
\end{theorem}
\begin{proof}
The cancellation rule gives the two conditions. If $u$ has both magnitudes positive and $v$ is nonzero, a zero product forces both magnitudes of $v$ to be positive: an axis vector would yield exactly one nonzero contribution. With a zero product and equal norms, set $r=\lambda q$, $t=\lambda p$ for some $\lambda>0$ and obtain $\lambda=1$. There are $s$ choices for the first relative sign and $s-1$ for the second. If $u$ has a nonzero first coordinate and zero second coordinate, orthogonality forces the first coordinate of $v$ to vanish. Its second magnitude is fixed by the equal norm and its sign has $s$ choices. The other axis is symmetric.
\end{proof}
To illustrate these relations, fix a common magnitude $p>0$ and take the $s^2$ vectors whose two coordinate magnitudes are both $p$. The quotient of the second sign by the first identifies an orientation class. The $s^2$ diagonals form $s$ classes of $s$ vectors each. Two different vectors in the same class are equal-norm oriented opposites; two vectors in different classes are oriented-orthogonal. Figure~\ref{fig:classes} shows these relations by their sign pairs, without assigning Euclidean angles to the branches.
Suppose we use the real score to identify opposite diagonals to a given diagonal. There are $(s-1)^2$ sign pairs that attain $M=-\msnorm{u}\msnorm{v}$. Among these metric antipodes, only $s-1$ are oriented opposites, while the remaining $(s-1)(s-2)$ belong to the $s(s-1)$ oriented-orthogonal diagonals. Consequently, among the metric antipodes in this finite population, the proportion that are not oriented opposites equals $(s-2)/(s-1)$, which tends to one as $s$ increases. This proportion compares two definitions on this family, rather than estimating misclassification over arbitrary vectors.

\begin{theorem}[Orthogonal capacity in two coordinates]\label{thm:capacity}
The maximum cardinality of a family of nonzero pairwise oriented-orthogonal vectors in $\Sg^2$ is $s$.
\end{theorem}
\begin{proof}
The $s$ vectors $w_d=(\ms{1}{1},\ms{d}{1})$, $d\in C_s$, are pairwise oriented-orthogonal by Theorem~\ref{thm:orth2}. A family containing an axis vector has at most two members: every other vector must lie on the other axis, and two nonzero vectors on that axis cannot be orthogonal. In a family of at least three non-axis vectors, let $\rho_i$ be the ratio of the first to second magnitude of vector $i$. Pairwise orthogonality requires $\rho_i\rho_j=1$ for $i\ne j$. Applying this condition to three indices forces all ratios to be one. All vectors therefore have equal magnitudes within each vector (not necessarily equal norms across vectors). Two such vectors from the same relative-sign class have equal relative contribution signs and a nonzero product, so at most one vector from each of the $s$ classes can occur. This proves the bound, including $s=2$.
\end{proof}
To verify Axiom~\ref{ax:perp}, write $v=\lambda\otimes u$ with $\lambda=\ms{h}{1}$, $h\ne1$. Equation~\eqref{eq:covariance}, applied to the unique two-coordinate product, gives $D_2(v,w)=\overline\lambda\otimes D_2(u,w)$. Multiplication by a nonzero sign preserves zero and nonzero values, so $D_2(v,w)=0$ if and only if $D_2(u,w)=0$. This completes the verification of the three geometric axioms. Oriented orthogonality describes the relative signs and magnitudes, separately from classical linear independence. Its capacity is a cardinality of pairwise orthogonal elements, comparable in this limited sense to the maximum cardinality of an orthogonal family in abstract orthogonality spaces \cite{Vetterlein2022}, not a linear dimension theorem. Placing the two-coordinate construction on disjoint coordinate blocks, and adding one axis vector for odd $k$, yields at least $s\lfloor k/2\rfloor+(k\bmod2)$ nonzero vectors with singleton zero grouping spectra for all distinct pairs. Within a block there are just two nonzero contributions; between blocks there are none. This is a lower bound, not a general dimension theorem.

\section{Grouping paths and distance conservation}\label{sec:paths}
A Givens rotation in a real vector space preserves the two norms, the distance and the dot product when applied to both vectors \cite{GolubVanLoan2013,Bindel2002}. A multisign matrix need not preserve these quantities. For $s=3$, consider the matrix
\[
 \frac{1}{\sqrt2}\begin{pmatrix}\ms{1}{1}&\ms{1}{1}\\\ms{2}{1}&\ms{1}{1}\end{pmatrix}
\]
which, under multisign matrix-vector evaluation, sends $(\ms{1}{1},\ms{1}{1})$ to $(\ms{1}{\sqrt2},0)$, but sends $(\ms{1}{1},\ms{3}{1})$ to zero. Thus it cannot be a common norm-preserving rotation.

Although the same matrix cannot generally be applied to both vectors, we can construct a pair-dependent Givens-type reduction. We align the reference vector with one axis and calculate the other vector so that it retains its norm and the local oriented product. For this local pair of coordinates, let the squared
norms be $R>0$ and $Q$, respectively, and let the
local product be $z=\ms{d}{m}$ if $z\ne0$.
If $z=0$, set $m=0$ and choose any $d\in C_s$
for notational convenience. Define
\begin{equation}\label{eq:axis-reduction}
 \widehat u=(\ms{1}{\sqrt R},0),\qquad
 \widehat v=\left(\ms{d}{\frac{m}{\sqrt R}},
 \ms{h}{\sqrt{Q-m^2/R}}\right),
\end{equation}
where $h$ is an arbitrary sign and zero magnitudes are
interpreted as zero. By \eqref{eq:bound}, the expression
under the square root is nonnegative. Substitution gives
the two original norms and $D_2(\widehat u,\widehat v)=z$.
Equation~\eqref{eq:axis-reduction} applies only when
$R>0$. If $R=0$, both reference components vanish
and both local contributions are zero. In this
degenerate case, we leave the local pair unchanged,
preserving its norms, distance and zero product.
The idealized construction is not required to change
a pair whose eliminated reference component is already
zero; the implementation leaves that local pair unchanged.
The transformation replaces the contributions $a,b$
by $a\oplus b,0$. It depends on the pair of vectors
and is not a common orthogonal linear transformation.

\begin{lemma}[Local metric contraction]\label{lem:defect}
For two contributions $a,b$ define $L(a,b)=\phi(a\oplus b)-\phi(a)-\phi(b)$. Then
\begin{equation}\label{eq:defect}
 L(a,b)=\begin{cases}
 2\min(|a|,|b|),&a,b\ne0\text{ with distinct nonneutral signs},\\
 0,&\text{otherwise}.
 \end{cases}
\end{equation}
If a reduction preserving both squared norms replaces $(a,b)$ by $(a\oplus b,0)$, the original squared distance minus the reconstructed squared distance equals $2L(a,b)$; in particular the distance does not increase.
\end{lemma}
\begin{proof}
If either contribution is zero, the identity property gives $L=0$. For like signs the magnitudes add and $\phi$ is additive. For one neutral and one nonneutral sign the cancellation produces the real difference $\phi(a)+\phi(b)$. For two distinct nonneutral signs the scalar score after addition is $-||a|-|b||$ and before addition is $-(|a|+|b|)$, giving \eqref{eq:defect}. The distance statement follows from \eqref{eq:M} with unchanged squared norms.
\end{proof}
Writing $L_j$ for the defect of the two children at internal node $j$, summing over the internal nodes gives the telescoping identity
\begin{equation}\label{eq:telescopic}
 \phi(D_T)-M=\sum_{j\in\operatorname{Int}(T)} L_j\geq0.
\end{equation}
For a forest using each original leaf exactly once, the same identity holds with the sum of the scores of its roots in place of $\phi(D_T)$. Hence an exact reduction to a single nonzero contribution preserves the squared distance precisely when $\phi(D_T)=M$. The reduction cannot increase the distance; a decrease at one node cannot be compensated for at a later node under the same merge rule. Over all abstract grouping trees, the minimum squared-distance defect for a norm-preserving single-contribution representation is
\[
 2\min_{z\in\Dg_s(u,v)}(\phi(z)-M).
\] Each such final value admits a norm-preserving representative of the form \eqref{eq:axis-reduction} by \eqref{eq:bound}; the zero-reference case is treated separately as above. This minimum does not assert that a fixed-pivot numerical implementation searches all trees or achieves the minimum. These conclusions concern a single remaining contribution, not necessarily a single jointly active coordinate. They do not yet determine what is possible if we leave both coordinates active.

\begin{theorem}[Existence of a lossless aggregation forest]\label{thm:forest}
Define the neutral and nonneutral totals by
\[ P=\sum_{a_i\text{ neutral}}|a_i|,\qquad N_d=\sum_{a_i\text{ of sign }d}|a_i|\quad(d\ne1).\]
Put $N=\sum_{d\ne1}N_d$, and denote the nonneutral totals in nonincreasing order by $N_{(1)},N_{(2)},\ldots$, padding with zeros. For an integer $r\geq1$, there exists a forest of binary aggregations with at most $r$ nonzero roots, using each original contribution exactly once as a leaf and satisfying $L=0$ at each merge, if and only if
\begin{equation}\label{eq:forest}
 P\geq N-\sum_{j=1}^r N_{(j)}.
\end{equation}
For $r=1$ a suitable sequential ordering suffices.
\end{theorem}

\begin{proof}
\textit{Necessity.}
Track the total magnitude associated with each sign
over the current roots. A lossless merge of equal
signs preserves these totals, while a merge of neutral
and nonneutral signs decreases both corresponding
totals by the same amount. Distinct nonzero
contributions with nonneutral signs cannot merge
without loss if their signs differ.

To obtain at most $r$ nonzero roots, all but at most
$r$ nonneutral classes must vanish. Eliminating a class
requires an equal amount of neutral magnitude.
The minimum total magnitude to eliminate is
$N-\sum_{j=1}^r N_{(j)}$. Since the available neutral
magnitude is $P$, the condition is necessary.

\textit{Sufficiency.}
If all contributions are zero, a single sequential
fold suffices. Otherwise, temporarily omit zero
contributions, since they do not affect any aggregation.

Aggregate all neutral contributions, using zero
as the initial accumulator if none exist, and choose
up to $r$ largest nonneutral classes to retain.

Sequentially merge the contributions of every
unselected class with the neutral accumulator.
By \eqref{eq:forest}, the available neutral magnitude
suffices to eliminate all these classes without loss.
After eliminating them, the remaining neutral
magnitude is
\[
 P'=P-\left(N-\sum_{j=1}^{r}N_{(j)}\right)\geq0.
\]

Process the retained classes one at a time using
the remaining magnitude $P'$. Continue to the next
class only when the accumulator is neutral or zero.
If it becomes nonneutral, finish aggregating the
current class and retain its result as a root.
Aggregate each remaining class independently.

If positive neutral magnitude remains, all nonneutral
classes have vanished and only one nonzero root
remains. Otherwise, at most $r$ nonzero roots remain.
Every merge satisfies $L=0$.

Reinsert the omitted zero contributions into any
tree without introducing loss.

\textit{Sequential aggregation.}
For $r=1$, the construction retains at most one
nonneutral class. Processing the neutral contributions,
the unselected classes, and finally the retained class
defines a single sequential fold in which every merge
is lossless. The omitted zero contributions can be
inserted at any position in this ordering.
\end{proof}

Theorem~\ref{thm:forest} refers to contributions rather
than the support of the two vectors. In a Givens-type
reduction, a coordinate eliminated from the reference
vector can still have a nonzero magnitude in the other
vector.

A lossless grouping under this binary merge rule does not always exist. For example,
for $s\geq4$, consider three unit contributions with
different nonneutral signs. Then $P=0$, and the condition
fails even for $r=2$.

Conversely, whenever the condition holds for $r=1$,
the theorem guarantees the existence of a lossless
sequential aggregation under a suitable permutation.
An arbitrary fixed permutation, however, may fail
to preserve the distance.

We therefore investigate whether more general
transformations can preserve the distance without
imposing the same merge rule.

\section{Geometrically admissible products}\label{sec:admissible}
For this section and the subsequent selection results we take $k\geq2$, unless explicitly stated otherwise. A one-coordinate pair can be embedded by appending a zero coordinate without changing any contribution or metric invariant. Our objective is to represent the pair in two coordinates, not necessarily to eliminate all but one contribution. We therefore redistribute magnitudes between the two coordinates rather than require each remaining contribution to arise from a lossless merge. We define
\begin{equation}\label{eq:G}
 \begin{aligned}
 \GG_s(u,v)=\{z\in\Dg_s(u,v):{}&\exists\,\widehat u,\widehat v\in\Sg^2,\ \msnorm{\widehat u}^2=R,\ \msnorm{\widehat v}^2=Q,\\
 &d_\Sigma(\widehat u,\widehat v)=d_\Sigma(u,v),\ D_2(\widehat u,\widehat v)=z\}.
 \end{aligned}
\end{equation}
Equation~\eqref{eq:G} combines algebraic attainability with geometric conservation.

\begin{theorem}[Necessary and sufficient two-coordinate admissibility]\label{thm:admissible}
Fix $R,Q\geq0$ and $M\in\mathbb R$ with $|M|\leq\sqrt{RQ}$. A multisign value $z$ is the two-coordinate oriented product of some pair with squared norms $R,Q$ and distance squared $R+Q-2M$ if and only if
\begin{equation}\label{eq:admissibility}
 \begin{cases}
 z=\ms{1}{M},&M>0,\\
 z=0,&M=0,\\
 z=\ms{2}{(-M)},&M<0,\ s=2,\\
 z=0\ \text{or } z=\ms{d}{m},\ d\ne1,\ 0<m\leq-M,&M<0,\ s>2.
 \end{cases}
\end{equation}
\end{theorem}
\begin{proof}
Let $a,b$ be the contributions of a representing pair. If they have distinct nonneutral signs and are nonzero, then $M=-(|a|+|b|)<0$. Their sum is zero or has a nonneutral sign and magnitude at most $-M$. In all other cases, Lemma~\ref{lem:defect} gives $\phi(z)=M$. These conditions are precisely those in \eqref{eq:admissibility}. If there are only two signs, the case of two distinct nonneutral signs cannot occur.

Conversely, if $\phi(z)=M$, choose two contributions $a=z,b=0$. Otherwise $s>2$, $M<0$, and $z$ is zero or has a nonneutral sign $d$. Put $m=|z|$ and choose magnitudes
\begin{equation}\label{eq:AB}
 A=\frac{-M+m}{2},\qquad B=\frac{-M-m}{2}.
\end{equation}
Assign $A$ to sign $d$ if $z\ne0$, and to any nonneutral sign otherwise; assign $B$ to a distinct nonneutral sign. Then $a\oplus b=z$ and $\phi(a)+\phi(b)=M$. In both constructions $A+B=|M|\leq\sqrt{RQ}$, with $A=|a|,B=|b|$. Lemma~\ref{lem:magnitudes} below supplies component magnitudes realizing these contributions and both prescribed squared norms. Assign signs to the components so their relative signs equal those of $a,b$ (arbitrary when the product is zero). Equation~\eqref{eq:M} then guarantees the required distance.
\end{proof}
\begin{lemma}[Realization of prescribed magnitudes]\label{lem:magnitudes}
For $R,Q,A,B\geq0$, the system
\begin{equation}\label{eq:magnitude-system}
 p^2+q^2=R,\quad r^2+t^2=Q,\quad pr=A,\quad qt=B
\end{equation}
has a solution with $p,q,r,t\geq0$ if and only if $(A+B)^2\leq RQ$.
\end{lemma}
\begin{proof}
Necessity follows from the Cauchy--Schwarz inequality:
\[
    (A+B)^2=(pr+qt)^2
    \leq(p^2+q^2)(r^2+t^2)=RQ.
\]

For sufficiency, assume $(A+B)^2\leq RQ$.
If $R=0$ or $Q=0$, this inequality forces $A=B=0$.
In all cases with $A=B=0$, take
$p=\sqrt R$, $t=\sqrt Q$, and $q=r=0$.
Otherwise, $R,Q>0$ and at least one prescribed
product is positive.

Appendix~\ref{app:magnitude-reconstruction} derives
the following reconstruction formulas by eliminating
variables from \eqref{eq:magnitude-system} and solving
the resulting quadratic equations. Set
\begin{align}
    \Delta
    &=(RQ-(A+B)^2)(RQ-(A-B)^2),
    \label{eq:delta}\\
    p^2
    &=\frac{RQ+A^2-B^2+\sqrt{\Delta}}{2Q},
    \label{eq:p2}\\
    t^2
    &=\frac{RQ-A^2+B^2+\sqrt{\Delta}}{2R}.
    \label{eq:t2}
\end{align}

The assumptions make both factors of $\Delta$
nonnegative. Moreover,
\begin{align*}
    &(RQ-|A^2-B^2|)^2-\Delta\\
    &\qquad=4RQ\min(A^2,B^2)\geq0.
\end{align*}
Since $RQ\geq(A+B)^2\geq|A^2-B^2|$, we obtain
\[
    \sqrt{\Delta}\leq RQ-|A^2-B^2|.
\]
Consequently, the displayed expressions satisfy
$0\leq p^2\leq R$ and $0\leq t^2\leq Q$.

Furthermore,
\begin{align*}
    RQ+A^2-B^2&\geq2A(A+B),\\
    RQ-A^2+B^2&\geq2B(A+B).
\end{align*}
Thus, $p$ is strictly positive if $A>0$, and $t$
is strictly positive if $B>0$.

If $A=0$, then $p=0$ occurs only when $B^2=RQ$.
In this case, take $p=r=0$, $q=\sqrt R$, and
$t=\sqrt Q$. Similarly, if $B=0$ and $A^2=RQ$,
take $p=\sqrt R$, $r=\sqrt Q$, and $q=t=0$.

Outside these boundary cases, take the positive
square roots $p$ and $t$ and set
\[
    r=\frac{A}{p},\qquad q=\frac{B}{t}.
\]
Let $x=p^2$ and $y=t^2$. From
\eqref{eq:p2} and \eqref{eq:t2}, we obtain
\begin{align*}
    x(Q-y)
    &=\frac{(RQ+A^2-B^2)^2-\Delta}{4RQ}\\
    &=A^2,\\
    y(R-x)
    &=\frac{(RQ-A^2+B^2)^2-\Delta}{4RQ}\\
    &=B^2.
\end{align*}
Since $x,y>0$, these identities yield
\[
    Q-y=\frac{A^2}{x}=r^2,
    \qquad
    R-x=\frac{B^2}{y}=q^2.
\]
Therefore, $r^2+t^2=Q$ and $p^2+q^2=R$.
By construction, $pr=A$ and $qt=B$.
Hence, all four constraints in
\eqref{eq:magnitude-system} hold simultaneously.
\end{proof}
Equations~\eqref{eq:AB}--\eqref{eq:t2} provide an exact algebraic certificate and a reconstruction formula. The implementation fixes a representative convention and evaluates reconstructed coordinates at extended precision; the exact certificate is separate from their numerical representation.

\begin{theorem}[Existence and constructive successive reduction]\label{thm:existence}
For every $u,v\in\Sg^k$ with $k\geq2$ and real nonnegative magnitudes, $\GG_s(u,v)$ is nonempty. There is a simultaneous permutation of the coordinates and a sequence of pair-dependent three-to-two reductions such that the final pair preserves both original norms, their distance and the product associated with the chosen sequential fold. Each intermediate representative preserves the corresponding prefix invariants. This sequence does not require enumeration of the full grouping spectrum.
\end{theorem}
\begin{proof}
Place all zero and neutral contributions first, followed by all nonneutral contributions in any order. For a prefix let $M_j$ be the sum of the scores and $z_j$ its sequential fold. While $M_j\geq0$, $z_j=\ms{1}{M_j}$, with the zero convention: neutral accumulation and subsequent cancellation with nonneutral terms are ordinary signed differences until crossing zero. Once $M_j<0$, subsequent contributions are all nonneutral. At the crossing, $z_j$ is nonneutral and $|z_j|=-M_j$. Inductively, if a later prefix has $z_j=0$ or a nonneutral value with $|z_j|\leq-M_j$, the next sum is again zero or nonneutral and its magnitude is at most $|z_j|+|a_{j+1}|\leq-M_{j+1}$. For $s=2$, after $M_j$ becomes negative every subsequent nonzero contribution has the same nonneutral sign, so the bound is an equality. Each prefix therefore satisfies \eqref{eq:admissibility}.

Represent the first two coordinates as a two-coordinate pair (or use the construction of Theorem~\ref{thm:admissible}). Write $R_j=\sum_{i\leq j}p_i^2$ and $Q_j=\sum_{i\leq j}q_i^2$ in the chosen order. At step $j+1$, append the next original coordinate to the representative. If its two root contributions are $b_j,c_j$, then $b_j\oplus c_j=z_j$ and $\phi(b_j)+\phi(c_j)=M_j$. The new three-coordinate pair has squared norms $R_j+p_{j+1}^2,Q_j+q_{j+1}^2$, metric score $M_{j+1}$ and grouped product $(b_j\oplus c_j)\oplus a_{j+1}=z_{j+1}$. Reconstruct it by Theorem~\ref{thm:admissible}; all four invariants match those of the enlarged original prefix. Induction gives the desired final pair after $k-2$ three-to-two steps. Its product is the evaluation of the specified original fold and thus belongs to $\Dg_s(u,v)$.
\end{proof}
To see the difference with a lossless merge, for $s\geq4$ consider $u=(\ms{1}{1},\ms{1}{1},\ms{1}{1})$ and $v=(\ms{2}{1},\ms{3}{1},\ms{4}{1})$, giving three unit contributions $\ms{2}{1},\ms{3}{1},\ms{4}{1}$. No lossless forest with two roots exists, but a sequential fold can produce $\ms{4}{1}$ with $M=-3$. Take $\widehat u=(\ms{1}{\sqrt2},\ms{1}{1})$ and $\widehat v=(\ms{4}{\sqrt2},\ms{2}{1})$. Both squared norms are $3$, the squared distance is $12$, and the product is $\ms{4}{1}$. Hence the desired reduction is possible by redistributing the magnitudes, even when it is not possible by lossless grouping alone. The transformation preserves the listed invariants of the specified pair. It is not a common embedding or an isometry of the entire ambient space: independently reconstructed pairs need not share the same representative for a given vector.

\section{Symmetries, orthogonality, and selection}\label{sec:selection}
\begin{proposition}[Maximal geometrically compatible spectrum]\label{prop:maximal}
The set $\GG_s(u,v)$ is the largest subset of $\Dg_s(u,v)$ in which each value admits a conservative two-coordinate representative. It is nonempty, recovers the unique two-coordinate product when $k=2$, and recovers the classical dot product when $s=2$. It is invariant under simultaneous coordinate permutations and common coordinate sign shifts; it satisfies $\GG_s(v,u)=\overline{\GG_s(u,v)}$. It satisfies the bounds in \eqref{eq:bound} and positive-real scaling of either input, i.e., $\GG_s(\ms{1}{\lambda}\otimes u,\ms{1}{\mu}\otimes v)=\ms{1}{\lambda\mu}\otimes\GG_s(u,v)$ for $\lambda,\mu>0$.
\end{proposition}
\begin{proof}
Theorem~\ref{thm:admissible} provides necessary and
sufficient conditions for membership once the original
spectrum is fixed. Therefore, any subset with the stated
property lies in $\GG_s(u,v)$, and $\GG_s(u,v)$ itself
satisfies this property by construction.

Nonemptiness follows from Theorem~\ref{thm:existence}.
When $k=2$, commutativity makes the spectrum a
singleton, and the original pair itself realizes
its unique element while preserving all invariants.
The real case also has a singleton spectrum.

Invariance under simultaneous coordinate permutations
and common sign shifts follows from
Definition~\ref{def:spectrum} and the invariance of $M$.
Reversing the pair conjugates the spectrum and preserves
$M$. Since \eqref{eq:admissibility} depends only on whether
a sign is neutral and on its magnitude, admissibility
commutes with conjugation.

Since $\GG_s(u,v)\subseteq\Dg_s(u,v)$,
the magnitude bounds established for the full
spectrum also hold for the admissible spectrum.

For positive real scalars $\lambda,\mu>0$, identify
$\lambda$ and $\mu$ with the neutral-sign multisign
elements $\ms{1}{\lambda}$ and $\ms{1}{\mu}$,
respectively. Scaling $u$ and $v$ by these elements
preserves all relative signs, scales $R$ by $\lambda^2$
and $Q$ by $\mu^2$, and scales both $M$ and every product
magnitude by $\lambda\mu$.
Consequently, \eqref{eq:admissibility} remains invariant
under positive-real scaling.
\end{proof}

Maximality is a set-inclusion statement under the specified attainability and conservation conditions; the substantive results are the explicit membership criterion and nonemptiness, rather than maximality alone. It does not establish an optimal scalar similarity or an optimal algorithm. The tuple $(R,Q,M,\GG_s(u,v))$ retains the two norms, the mutual distance and the admissible oriented products for the given pair. For example, equal-norm vectors on different axes have $D_2=0$ and $M=0$, while the pair $u,w$ in Example~\ref{ex:naive} has $D_2=0$ and $M=-2$. The same oriented product does not necessarily determine the distance.

For $s>2$ and $M<0$, the admissibility filter has a simpler description on the attainable spectrum: it removes precisely the positive-magnitude neutral elements. Indeed, if an attainable value is nonneutral, \eqref{eq:telescopic} implies $-|z|=\phi(z)\geq M$, so its magnitude already satisfies \eqref{eq:admissibility}; zero is admissible as well. For $M\geq0$, the admissible spectrum is a singleton by Theorems~\ref{thm:admissible} and \ref{thm:existence}. This simplification concerns attainable values only, not arbitrary proposed multisign numbers.

\begin{theorem}[Obstruction to universal
conjugation-equivariant scalar selection]
\label{thm:obstruction}
For any $s>2$ and any fixed $k\geq3$,
no selector $F(u,v)\in\GG_s(u,v)$ can satisfy
both simultaneous permutation invariance and
conjugation equivariance,
$F(v,u)=\overline{F(u,v)}$, for all pairs.
\end{theorem}

\begin{proof}
Choose a sign $h$ with $h\ne h^{-1}$, which exists in $C_s$ for $s>2$. Consider
\[
 u=(\ms{1}{1},\ms{h}{1},\ms{1}{1}),\qquad
 v=(\ms{h}{1},\ms{1}{1},\ms{1}{1}).
\]
For $k>3$, pad both vectors with zeros. Exchanging the first two coordinates simultaneously transforms $(u,v)$ into $(v,u)$. Permutation invariance therefore requires $F(v,u)=F(u,v)$, without any assumption of common coordinate sign-shift invariance.

The three nonzero relative contributions are $\ms{h}{1}$, $\ms{h^{-1}}{1}$ and $\ms{1}{1}$. Every binary sum of two distinct unit contributions cancels, so
\[
 \Dg_s(u,v)=\{\ms{1}{1},\ms{h}{1},\ms{h^{-1}}{1}\}.
\]
Here $M=-1-1+1=-1$, and \eqref{eq:admissibility} gives
\[
 \GG_s(u,v)=\{\ms{h}{1},\ms{h^{-1}}{1}\}.
\]
Conjugation equivariance additionally requires $F(v,u)=\overline{F(u,v)}$. Thus $F(u,v)=\overline{F(u,v)}$, but neither admissible value is fixed by conjugation because $h\ne h^{-1}$. Hence no such selector exists.
\end{proof}

\begin{proposition}[Exact criterion for a conjugation-compatible choice]\label{prop:fixed}
Let $A$ denote the multiset of nonzero contributions and $\bar A$ its conjugate (with the empty multiset allowed). Write $M(A)=\sum_{a\in A}\phi(a)$, counting multiplicities, and write $\GG_s(A)$ for the subset of the grouping spectrum of $A$ that satisfies \eqref{eq:admissibility} with this score. For realizable inputs the bound $|M(A)|\leq\sqrt{RQ}$ already holds, so membership depends only on $A$, not on the separate norms. Every finite multiset of nonzero multisign contributions is realizable: use neutral unit reference components and the given contributions as the other components, padding with zero coordinates to reach dimension at least two when necessary. The empty multiset has grouping spectrum $\{0\}$ and is realized by a zero pair. On the conjugation orbit of a given multiset $A$, a selector depending only on $A$ can be made conjugation-equivariant if and only if either $A\ne\bar A$, or $\GG_s(A)$ contains a conjugation-fixed element. A fixed element is zero, a neutral element, or (when $s$ is even) an element of sign $1+s/2$.
\end{proposition}

\begin{proof}
By Proposition~\ref{prop:maximal},
$\GG_s(\bar A)=\overline{\GG_s(A)}$.
Moreover, Theorem~\ref{thm:existence} guarantees
that the admissible spectrum is nonempty.

For a two-element conjugation orbit, choose any
$z\in\GG_s(A)$ and define
\[
    F(A)=z,\qquad F(\bar A)=\bar z.
\]
The conjugation equivariance of the admissible
spectrum guarantees that $\bar z\in\GG_s(\bar A)$.

For a one-element orbit, $A=\bar A$, so conjugation
equivariance requires
\[
    F(A)=\overline{F(A)}.
\]
Hence, a conjugation-equivariant selector exists
on this orbit if and only if $\GG_s(A)$ contains
a conjugation-fixed element.

Zero is fixed under conjugation. For a nonzero
element, its sign must be self-inverse.
The corresponding sign labels satisfy
\[
    2(d-1)\equiv0\pmod{s}.
\]
The solutions are $d=1$ for odd $s$, and
$d=1$ or $d=1+s/2$ for even $s$.
This establishes the stated criterion.
\end{proof}

The multiset $A$ discards the individual component magnitudes and the coordinates where the product vanishes. Its self-conjugacy is therefore weaker than equivalence of the full pair to its reversal under simultaneous coordinate permutations and common coordinate sign shifts. The complete invariant of a pair under simultaneous coordinate permutations and common coordinate sign shifts is the multiset
\[
 \mathcal B(u,v)=\{(p_i,q_i,\eta_i):1\leq i\leq k\}_{\mathrm{multi}},
 \qquad \eta_i=\begin{cases}e_i/d_i,&p_iq_i>0,\\0,&p_iq_i=0.\end{cases}
\]

Equal multisets admit a permutation matching their triples. On each matched coordinate, a common cyclic shift aligns both nonzero signs because their quotient agrees, aligns the sole nonzero sign if one component vanishes, or has no effect if both vanish. The converse follows directly from invariance of the triples. Pair reversal acts on this invariant by $(p,q,\eta)\mapsto(q,p,\eta^{-1})$, with $0$ mapped to $0$ in the last entry. Consequently, on an orbit of full pairs under these transformations and reversal, a scalar selector satisfying both input invariances and conjugation equivariance exists exactly when $\mathcal B(u,v)\ne\mathcal B(v,u)$ or $\GG_s(u,v)$ contains a conjugation-fixed value: choose a value and its conjugate on distinct reversal classes, or a fixed value on a single class. This orbitwise assertion imposes only these three symmetries, not additional scalar covariance requirements. In particular, the obstruction for $A$-based selectors need not be an obstruction on the corresponding full-pair orbit. For $s=3$, take $u=(\ms{1}{1},\ms{1}{1},\ms{1}{1},0)$ and $v=(\ms{1}{1},\ms{2}{1},\ms{3}{1},\ms{1}{1})$. Here $A=\bar A$, $\GG_3=\{\ms{2}{1},\ms{3}{1}\}$ has no fixed element, but the different support sizes distinguish the two reversal classes. Our policy uses only relative contributions; structural ambiguity therefore refers to Proposition~\ref{prop:fixed}.

Before imposing geometric admissibility, define a deterministic canonical sequential product $C(A)$ as follows. Sort the nonzero contributions lexicographically by (sign label, magnitude). The implementation may retain zero leaves, represented by $(0,0)$; they do not affect the selected value. Compare the sorted lists for $A$ and $\bar A$. If they differ, take the smaller list, evaluate a left fold starting at zero, and conjugate the result if the chosen list represents $\bar A$. Equivalently, fold the original contributions in the order induced by the chosen orientation. If the lists coincide, visit the non-fixed conjugate pairs in increasing (sign, magnitude) order of the member with smaller sign, placing each matched pair consecutively; then append the fixed contributions in increasing (sign, magnitude) order. The implementation respects multiplicities and orders equal keys stably by their original coordinate indices. Each consecutive conjugate pair cancels because the accumulator starts at zero and returns to zero after the pair. The remaining nonzero fixed signs number at most two (zero leaves, if retained, are identities), so their fold is fixed by conjugation. Thus $C(A)$ is permutation-invariant and conjugation-equivariant, and has a sequential witness, although its prefixes need not be geometrically admissible. The functions \texttt{orders} and \texttt{fold} in \texttt{Conservative.cpp} implement this convention.

\begin{proposition}[Independent sign covariance can conflict with admissibility]\label{prop:covfail}
The full spectrum satisfies \eqref{eq:covariance}, but the admissible spectrum need not satisfy it for independent sign rotations of the inputs. Moreover, for $s=3$ and $k\geq3$ no single-valued selector from the full spectrum can be both invariant under simultaneous permutations and common coordinate shifts and equivariant under every independent sign rotation.
\end{proposition}
\begin{proof}
Use the three unit contributions of signs $1,2,3$ (and zero padding if $k>3$), realized with unit neutral reference components. After rotating the second input, a simultaneous coordinate permutation restores the original pair. Rotating the second input by sign $2$ permutes this multiset cyclically, so it remains unchanged. Its full spectrum is the three unit elements and its admissible set is $\{\ms{2}{1},\ms{3}{1}\}$. The latter set changes under multiplication by sign $2$, even though the rotated multiset is unchanged. Thus admissible-spectrum covariance fails. Any invariant univalued selector on the full spectrum would be unchanged by the cyclic permutation, but no nonzero element is fixed by multiplication by sign $2$; zero is not in the full spectrum. This proves the second claim.
\end{proof}
An independent sign rotation of one vector may change its distance to the other. Thus, covariance under such rotations is not necessarily consistent with metric preservation. Common sign shifts and positive magnitude scaling are different in this respect. Additivity also fails. For $s=3$, take $u=(\ms{1}{1},\ms{1}{1})$, $v=(\ms{1}{1},\ms{2}{1})$ and $w=(\ms{3}{1},0)$. Then $D_2(u,v)\oplus D_2(u,w)=\ms{3}{1}$, whereas $D_2(u,v\oplus w)=\ms{2}{1}$ for coordinatewise addition. We therefore use the term oriented dot product, without implying that the operation is a bilinear inner product.

\subsection{Orthogonality with a spectrum}\label{sec:orth-spectrum}
Define existential and universal oriented orthogonality using the full spectrum by $0\in\Dg_s$ and $\Dg_s=\{0\}$, respectively. Define their conservative analogues by
\begin{equation}\label{eq:orthG}
 u\perp_E^G v\iff0\in\GG_s(u,v),\qquad
 u\perp_U^G v\iff\GG_s(u,v)=\{0\}.
\end{equation}
The existential condition resembles null-set membership in tract pairings \cite{BakerBowler2019,Anderson2019}, but uses attainable evaluations and metric admissibility rather than a prescribed null set. If a selector returns one value $F(u,v)\in\GG_s(u,v)$, we can also define orthogonality by $F(u,v)=0$. This relation is not necessarily symmetric for an arbitrary selector. In contrast, the two relations in \eqref{eq:orthG} are symmetric by conjugation of the admissible spectrum.
\begin{corollary}[Metric and oriented zero relations]\label{cor:zero}
For every pair, $0\in\Dg_s(u,v)$ if and only if $0\in\GG_s(u,v)$. Full universal orthogonality implies conservative universal orthogonality. Zero metric polarization $M=0$ implies $\GG_s(u,v)=\{0\}$. Every full-spectrum selector that returns zero has a geometrically admissible output. For a canonical-first conservative selector, canonical orthogonality is therefore always preserved.
\end{corollary}
\begin{proof}
If zero is in the original spectrum then \eqref{eq:telescopic} implies $M\leq0$. For $s>2$, zero is geometrically admissible for every such $M$; for $s=2$, the singleton real spectrum implies $M=0$. The converse follows from $\GG_s\subseteq\Dg_s$. Nonemptiness gives the universal implication, and \eqref{eq:admissibility} implies that zero is the only admissible value when $M=0$. A canonical-first selector retains the canonical result whenever it is admissible.
\end{proof}
For any such scalar selector, $\perp_U^G\Rightarrow\perp_F\Rightarrow\perp_E^G$. In two coordinates all three relations coincide. In more than two coordinates they need not coincide, even if all products considered are geometrically admissible. For example, take $s=3$ and contributions $\ms{1}{1},\ms{2}{1},\ms{3}{1},\ms{3}{1}$. Pairing the first two contributions and the last two gives $\ms{3}{2}$, while pairing each of the first two with a different sign-$3$ contribution gives zero. Both values are admissible because $M=-2$. Thus existential orthogonality does not imply universal orthogonality. These are different ways of quantifying over the possible oriented products, not classifications relative to an independent Euclidean ground truth.

Axiom~\ref{ax:perp} concerns two coordinates. In higher dimensions, \eqref{eq:covariance} preserves the full-spectrum existential and universal zero relations under independent nonzero scalar actions, and Corollary~\ref{cor:zero} gives the same invariance for conservative existential orthogonality. Conservative universal orthogonality need not be invariant under independent sign rotations. For $s=3$, take $u=(\ms{1}{1},\ms{1}{1},\ms{1}{1})$ and $v=(\ms{1}{2},\ms{2}{1},\ms{3}{1})$. Here $M=0$, $\Dg_3=\{0,\ms{1}{2}\}$ and $\GG_3=\{0\}$. Replacing $v$ by $\ms{2}{1}\otimes v$ gives $M=-2$ and $\GG_3=\{0,\ms{2}{2}\}$ by \eqref{eq:covariance} and \eqref{eq:admissibility}. The new vector is an equal-norm oriented opposite of $v$, but the conservative universal relation changes. The symmetry-aware selector likewise returns zero in the first case and $\ms{2}{2}$ in the second: the latter canonical order cancels the two unit contributions before adding the magnitude-two contribution. Thus a higher-dimensional analogue of Axiom~\ref{ax:perp} depends on the chosen zero relation.

\subsection{Choosing a result rather than a set}\label{sec:policy}
The fixed-point obstruction does not require continuity, unlike the canonicalization obstructions discussed in \cite{Dym2024}. Let $C(A)$ denote the exact canonical product described above. Its construction supplies a sequential witness. The neutral-first fallback uses the same lexicographically smaller orientation as above (the original orientation on a tie), but simply sorts by (sign label, magnitude), without consecutive conjugate pairing. Zero and neutral contributions therefore precede all nonneutral contributions. The existence theorem is independent of the ordering within the nonneutral block. The direct fold policy retains $C(A)$ if it satisfies \eqref{eq:admissibility} and otherwise uses the neutral-first order of Theorem~\ref{thm:existence}. The direct fold retains every admissible canonical value; no admissible selector can retain more. Canonical retention alone, however, does not ensure symmetry.

Using Proposition~\ref{prop:fixed}, we extend the policy to select a scalar whenever the conjugation orbit of $A$ permits it. For $A\ne\bar A$, we evaluate the direct fold in the orientation determined by the lexicographically smaller of the two sorted multisets, and conjugate the result for the other orientation. For $A=\bar A$, we retain $C(A)$ if admissible. Otherwise we calculate the neutral-first value and return it if fixed by conjugation. If this value is not fixed, we search the exact admissible spectrum. We choose the smallest fixed element in the order given first by its sign label and then by its magnitude, with zero first. If no fixed element exists, we return the entire admissible spectrum and identify the input as structurally ambiguous. If enumeration reaches the implementation limits, we report an unresolved search without returning a symmetry-breaking scalar.

\begin{proposition}[Symmetry-aware selection]\label{prop:symselector}
With complete enumeration when required, the procedure just defined returns a nonempty set $H(A)\subseteq\GG_s(A)$, invariant under permutations and common coordinate sign shifts, such that $H(\bar A)=\overline{H(A)}$. It returns a singleton whenever a conjugation-equivariant scalar choice exists on the conjugation orbit of $A$ (under complete enumeration when required). A singleton denotes a selected value, not necessarily a singleton admissible spectrum. The symmetry guarantee concerns the selected values; it does not require the reconstructed coordinate labels or grouping witnesses to transform equivariantly. Moreover, it retains every admissible canonical product. With finite computational budgets, the same value guarantees hold for resolved outputs; an unresolved status is not a claim of structural ambiguity. The finite-budget status is a property of the implementation and its limits, rather than of the mathematical multiset alone.
\end{proposition}

\begin{proof}
For $A\ne\bar A$, the canonical and neutral-first orders are defined in a common orientation, and conjugation commutes with the sum. Thus the two outputs are conjugate singletons. For $A=\bar A$, any admissible canonical value is fixed by the construction of $C$. The next two scalar-return branches also require a fixed value, so their singletons are invariant under conjugation. If these branches cannot return a value and enumeration is complete, either a fixed element exists and is found, or none exists and Proposition~\ref{prop:fixed} excludes every conjugation-equivariant scalar selector depending only on $A$ on that orbit. In the latter case the complete set $\GG_s(A)$ is nonempty and invariant by Proposition~\ref{prop:maximal}. The calculation depends on the multiset of exact contributions and on its metric score, so the stated input invariances follow. The first branch preserves each admissible canonical value. The budget-limited implementation distinguishes an incomplete search from the complete absence of a fixed element; it makes no selection on unresolved inputs.
\end{proof}

The symmetric zero relation associated with a resolved selection is $H(A)=\{0\}$. Structural ambiguity cannot contain zero because zero is a fixed element. A caller that insists on a scalar even on structurally ambiguous inputs must either relax the contribution-based symmetry requirement or use additional input information where the full-pair orbit permits a scalar choice. Theorem~\ref{thm:obstruction} still excludes a universally valid scalar rule with permutation invariance and conjugation equivariance, even without common coordinate sign-shift invariance.

Selecting a product does not establish successive reachability. For a sequential order, each intermediate product must satisfy \eqref{eq:admissibility} with the metric score of its prefix for the particular successive conservative reconstruction considered here. The constructive successive fold uses a prescribed canonical sequential order if its prefixes are admissible and its final value is the intended canonical product; otherwise it uses the neutral-first order. A canonical sequential witness alone does not establish prefix admissibility. To preserve a prescribed final product, we also implement an exact search over alternative prefix-admissible permutations. For a geometrically admissible target, this search returns a witness, a proof that no such sequential witness exists if the search is complete, or an unresolved status when limited by the budget. The search rejects geometrically inadmissible targets separately. The mathematical criterion applies to real magnitudes, whereas the exact software interface accepts only valid dyadic target encodings on its supported grid (Section~\ref{sec:algorithms}). Invalid encodings indicate input errors rather than geometric inadmissibility. An attainable product that admits a direct representation need not have a sequential witness, as the following example shows.

\begin{example}[Direct realization versus sequential reachability]\label{ex:comb}
Let the contributions be $a=\ms{1}{2}$, $b=\ms{1}{3}$, $c=\ms{2}{2}$, $d=\ms{2}{3}$, $e=\ms{3}{3}$, so $M=-3$. The tree $(a\oplus d)\oplus((b\oplus c)\oplus e)$ yields $\ms{3}{1}$, which is geometrically admissible. No sequential permutation yields this value. Indeed, $e$ is the only leaf of sign $3$. Once that sign is lost it cannot reappear. To finish with magnitude $1$, the magnitude of the accumulator immediately before adding $e$ plus the total magnitudes of all later leaves must equal $2$. If no leaf follows $e$, the previous accumulator is zero because the two signs have total magnitude $5$ each. If one leaf of magnitude $2$ follows $e$, the previous accumulator has magnitude $2$ because precisely that leaf was omitted. All other suffixes have total magnitude greater than $2$. None yields $\ms{3}{1}$. Therefore direct admissibility is strictly more general than reachability by sequential prefix-admissible reductions.
\end{example}

\section{Algorithms and evaluation protocol}\label{sec:algorithms}
\subsection{Exact spectrum and selection}
For a multiset $A$ of nonzero contributions, an exact reference algorithm evaluates the recursion
\begin{equation}\label{eq:dp}
 S(A)=\bigcup_{\substack{B\uplus C=A\\B,C\ne\varnothing}}
 \{x\oplus y:x\in S(B),\ y\in S(C)\},
\end{equation}
where $S(\{a\})=\{a\}$ and $S(\varnothing)=\{0\}$. Every binary tree decomposes into two subtrees at its root. Conversely, combining two trees on complementary submultisets gives a tree on $A$. The recursion is therefore exact by induction. We group equal nonzero contributions and store the spectrum for each submultiset; the C++ implementation uses a bottom-up traversal of these states. If at most two nonzero signs occur, associativity gives a singleton by one sequential fold, subject to the routine's input-size and operation limits. Otherwise the number of states and results may grow combinatorially. We obtain $\GG_s$ by filtering the exact spectrum through \eqref{eq:admissibility}. If the search reaches its computational budget, we do not interpret the incomplete enumeration as a complete spectrum.

The direct fold calculates the contributions, $R,Q,M$, and the canonical product, falling back to the neutral-first order if the product is inadmissible. It constructs a certificate from the final totals, whereas the successive fold checks prefix admissibility and constructs a certificate for each prefix. Both use Theorem~\ref{thm:admissible} to calculate the final representative. For symmetry-aware selection, the constructive calculation suffices unless the multiset is self-conjugate and the resulting value is not conjugation-fixed. The implementation enumerates the admissible spectrum only in this exceptional branch; other algorithms need not perform the same work.

 The implementation limits exact spectrum enumeration to 256 original coordinates, with default limits of $10^6$ operations and $10^5$ multiset states. The prescribed-product search has a separate default limit of $10^6$ operations and, after testing the constructive orders, limits the effective nonzero support to 256. Exceeding a limit raises a budget or dimension exception in the full-spectrum routine and produces an unresolved status when caught by the selector; the prefix-search routine returns its own unresolved status. None of these outcomes is an impossibility certificate. In the selection API, \texttt{unique\_selection} denotes a returned singleton, \texttt{structural\_ambiguity} denotes the complete admissible set with no conjugation-fixed value on a self-conjugate input, and \texttt{unresolved} denotes an incomplete search. These statuses concern the contribution-based policy. Zero padding can change the resolution status, since the exceptional enumeration uses the original dimension, even though the mathematical spectrum and choice depend only on nonzero contributions.

 For deterministic folds, including canonical sorting and conjugate pairing, a comparison sort with linear auxiliary storage requires $O(k\log k)$ comparisons, followed by $O(k)$ arithmetic operations and stored numerical entries. These bounds exclude bit complexity and the character length of serialized witnesses (coordinate indices can require $O(\log k)$ digits). The corresponding neutral-first existence witness needs only $O(k)$ arithmetic operations for a prescribed order. For exact enumeration, if the distinct contribution types have multiplicities $n_1,\ldots,n_m$, at most $\prod_{j=1}^m(n_j+1)$ submultisets can occur as memoization keys. This bounds the number of submultiset states, including the empty state; it does not bound the number of distinct products or all pairwise combinations per state. In the nonassociative branch the implementation budgets the Cartesian product of multiplicity ranges before enumeration, and charges an operation for each pair of child values combined. The budget is not a bound on every elementary instruction, partition-generation overhead or witness serialization. We count arithmetic operations, not bit operations; the size of the exact integers, the precision of reconstruction and serialization also influence the running time.

To find a prescribed successive product, we validate the target encoding, reject geometrically inadmissible targets and test the canonical and neutral-first orders. The encoding must specify a valid sign and a magnitude on the $2^{-2149}$ grid, subject to the implementation's representation limits. The statuses \texttt{inadmissible}, \texttt{found}, \texttt{no\_prefix\_witness} and \texttt{unresolved} distinguish geometric rejection, a certified witness, a completed unsuccessful search and a budget-limited search, respectively. If neither order succeeds, the search state contains the remaining nonzero multiset $B$ and the accumulator $z$. We can append zero contributions after the search without affecting prefix scores or products. The remaining multiset and original score determine the prefix score $M_j$. We try each distinct possible next contribution $a\in B$ and prune the branch if $z\oplus a$ is not admissible for $M_j+\phi(a)$. We store failed states to avoid exploring the same subproblem again. The recursion is complete for the finite family of prefix-admissible sequential orders when its search is not limited. It does not enumerate general binary trees. We use a separate Python rational-arithmetic oracle to verify the exceptional conjugation cases and the alternative sequential witnesses. Geometric admissibility alone is not an attainability certificate: for a prescribed value not supplied with a grouping witness, a successful prefix search establishes attainability as well.

\subsection{Implementation and numerical verification}
We implement the alternative definitions in a single C++ library with a Python interface through pybind11. The grouped and Givens-type benchmark baselines use long-double intermediate arithmetic and binary64 outputs; the exact constructive and spectrum methods use integer-based certificates. In the Givens-type baseline, the reported product is the algebraic evaluation of the selected trajectory after a numerical consistency check against the local reductions. Consequently the timing comparison includes different arithmetic and output requirements. The library exposes separate methods for the exact canonical product, full spectrum, Givens-type calculation, direct and successive folds, symmetry-aware selector and prescribed-product prefix search. The input magnitudes are finite binary64 real numbers, with a common number of signs. Every finite binary64 magnitude is an integer multiple of $2^{-1074}$. Products and squares are therefore integer multiples of $2^{-2148}$, and the half-sums used in the reconstruction are integer multiples of $2^{-2149}$. We represent these quantities by arbitrary-size integers in the latter unit. The algebraic certificates are exact relative to the stored binary64 inputs. Exact accumulation in ordinary floating-point summation \cite{Neal2015} removes rounding-induced order dependence; in our setting exact arithmetic instead exposes the grouping dependence intrinsic to $\oplus$. We calculate the representative coordinates with a floating-point precision of 4608 bits, and return them separately from the exact certificate. The certificate specifies the exact squared norms, metric score, squared distance, selected value and the two root contributions. The separate grouping witness certifies that the selected value is attainable from the original contributions.

The tests \texttt{test\_conservation.py} and \texttt{test\_selection.py} verify the exact totals, root contributions, the original grouping witness, geometric admissibility and, for successive reduction, each prefix certificate. We independently verify reconstructed coordinates using Python decimal arithmetic with 1600 digits. The numerical acceptance threshold is $10^{-80}$. We normalize the squared-norm errors by the respective original squared norms (or by $R+Q$ when the respective norm vanishes), the squared-distance error by $R+Q$, and the branch-distance errors of the selected product and the two root contributions by $\sqrt{RQ}$. We replace any remaining zero normalizer by one. We also check the sign of each nonzero selected product and calculate relative errors for nonzero squared distances and products, since a small normalized error can conceal a large relative error near cancellation. For a zero target distance, we record the normalized squared-distance error in the relative-distance field. For a zero target product, we set the relative-product field to zero and use the normalized product error to test reconstruction. Exporting coordinates as binary64 is optional, and the implementation rejects a nonzero reconstructed magnitude that rounds to zero or a magnitude exceeding the finite binary64 range. Other rounded outputs need not preserve the invariants exactly.

The C++ successive reduction passes exact certificates between steps and materializes only the final coordinates, avoiding repeated binary64 rounding. Our numerical results refer to this implementation.

\subsection{Sample and paired comparison}\label{sec:design}
We compare the definitions on a common stratified sample of 18,000 pairs. We combine six sign counts $s\in\{2,3,4,5,8,16\}$, five dimensions $k\in\{2,3,5,8,12\}$, six magnitude distributions and five nominal probabilities $\{0,.25,.5,.75,.9\}$ of a zero coordinate, with 20 pairs per cell. We set each coordinate of each vector to zero independently with the specified probability; otherwise we sample its sign uniformly. The magnitudes are unit, integer uniform on $\{1,\ldots,8\}$, continuous uniform on $[0.01,10]$, normal with mean 5 and standard deviation 2, with values below 0.01 replaced by 0.01, lognormal with log-parameters $(0,2)$, or $2^j$ with integer $j$ uniform on $[-400,400]$. The base seed is 265. We add 27 deterministic cases to study zero support, cancellation, symmetry, near alignment, extreme magnitudes and the one-coordinate embedding. We exclude these diagnostics from stratified percentages.

We compare lossless grouping feasibility with conservative pair reconstruction on matching inputs. The exact grouping screen does not numerically replay all Givens rotations. We limit full-spectrum enumeration to $10^6$ operations and $10^5$ multiset states, with an independent Python spectrum check for dimensions up to eight in the fold campaign. Cardinality rates refer only to completed spectra. We run the symmetry-aware selection campaign on the same seeded design. For each returned value we verify the exact grouping witness, its certificate and the reconstructed coordinates, and test conjugation under pair reversal, as well as one seeded common sign shift and one seeded common coordinate permutation per pair, comparing selected value sets and status (not serialized witnesses or reconstructed coordinate labels). We search for a successive witness for each returned value and verify its prefix certificates. We treat neither diagnostic cases nor repeated method measurements on the same pair as independent random observations.

The benchmark uses five dimensions $10,10^2,10^3,10^4,10^5$, six sign counts, uniform magnitudes, nominal zero probabilities 0 and 0.5, and three repetitions. We measure nine methods on each configuration: grouped and Givens-type folds, exact direct fold product, direct and successive certificates, their respective reconstructed pairs, and symmetry-aware selection with and without reconstruction. This design yields 60 factor combinations, 180 seeded input pairs and 1,620 paired timings (base seed 626). We ran the primary experiments on an AMD Ryzen 9 3900X processor (12 cores, 24 logical processors) with 128 GiB of RAM, using Ubuntu 24.04.1 LTS under WSL2 on Windows 11 Pro (Linux kernel 6.6.87.2). The software environment comprises CPython 3.8.18, Anaconda GCC/G++ 11.2.0, pybind11 2.13.6 and Boost 1.88.0. The C++17 build script specifies \texttt{-O2}, \texttt{-mavx2}, \texttt{-mfma} and \texttt{-fopenmp}. The fold and selection campaigns use 22 workers each; the benchmark uses one worker. All three primary campaigns use the same compiled module. We shuffle method order within each input configuration and measure elapsed time using Python's \texttt{time.perf\_counter}. We exclude supplementary timings from a different environment. We retain the separate fold and path-screen results for comparisons and numerical checks not repeated by the selection campaign. Timings describe this implementation and environment, not hardware-independent bounds, statistical equivalence or worst-case cost. The design weights all factor combinations equally; its pooled proportions are descriptive of this design rather than estimates for an external population.

\subsection{Supplementary exact audit}
We independently reconstruct the full spectra for the 44 direct-fold conjugation failures and the two direct/successive fold disagreements. We use exact rational arithmetic to calculate fixed admissible values and search for prefix-admissible orders, without calling the C++ engine in this audit. We also enumerate all multisets of zero to five nonzero contributions with signs in $C_s$ for $s\in\{2,3,4\}$ and magnitudes in $\{1,2\}$. This gives 1,875 multisets, including an empty multiset for each $s$. An independent pair-merging recursion checks the telescoping bound, nonemptiness, conjugation, zero membership, exact root certificates, prefix-admissible folds and the forest criterion for $r=1,2,3$. We separately compare the C++ selector with the independent oracle on the 1,872 nonempty multisets. Finite enumeration complements the proofs rather than replacing them.

\section{Results}\label{sec:results}
\subsection{Conservation and the role of coordinate order}
In the fold campaign, all 18,027 cases pass the certificate and numerical acceptance tests for direct and successive reconstruction. All 18,000 sampled pairs pass the tested simultaneous-permutation and common-coordinate sign-shift checks. We obtain a complete exact spectrum for 17,523 sampled pairs and 27 diagnostics; 477 sampled pairs reach the enumeration budget. All 14,427 completed independent Python spectrum comparisons agree with C++ (14,400 sampled pairs and 27 diagnostics). Even when the enumeration is incomplete, we can verify that the value of the constructive fold belongs to the full spectrum by evaluating its grouping witness.

Table~\ref{tab:paths} compares progressively less restrictive grouping policies on 18,000 sampled pairs. Its final row uses pair reconstruction rather than a two-root forest, changing the transformation itself rather than the search order.
\begin{table}[htbp]
\centering\small
\caption{Lossless grouping screens and conservative pair reconstruction.}\label{tab:paths}
\begin{tabular}{lrr}
\hline
Strategy & Count & \% \\ \hline
Input order, descending elimination & 13,257 & 73.65 \\
Canonical order, one accumulator & 13,684 & 76.02 \\
Best permutation, one accumulator & 14,047 & 78.04 \\
Best permutation, one pivot, two roots & 16,092 & 89.40 \\
Free two-root forest (lossless criterion) & 16,268 & 90.38 \\
\hline
Conservative two-coordinate reconstruction & 18,000 & 100.00 \\ \hline
\end{tabular}
\end{table}
The path screen in \texttt{path\_analysis/screen\_paths\_standard.py} uses exact rational arithmetic. Its fixed-pivot policy folds the first coordinate with the eliminated coordinates in reverse order, leaving the other retained coordinates untouched. Its canonical input permutation is the historical path-screen convention in \texttt{geometry\_paths.py}: construct the conjugation-aware sorted sequence, then reverse its tail so that descending elimination evaluates the intended fold. The one-pivot two-root feasibility test tries each coordinate as an untouched singleton and applies the one-root criterion to its complement; the free two-root screen applies the two-root forest criterion. These screens are distinct from the pair-dependent conservative reconstruction. Regenerating the seeded screen reproduces all ten archived feasibility flags for each of the 18,000 inputs. The best one-root permutation adds 363 feasible cases to the canonical order. Theorem~\ref{thm:forest} guarantees a sequential order whenever the one-root criterion holds. The free two-root forest count exceeds the reported one-pivot count by 176. These counts do not establish that a pivot implementation exhausts all forests. Nevertheless, 1,732 pairs do not admit a lossless two-root forest under the merge rule. All of them admit the conservative reconstruction described in Theorem~\ref{thm:existence}.

The literal-elimination screen identifies 8,909 pairs admitting an elimination schedule with two retained coordinate slots in which every eliminated slot becomes zero in both vectors. To see the criterion, consider a merge of two coordinates with positive reference magnitudes. In \eqref{eq:axis-reduction}, the eliminated magnitude of the second vector is zero exactly when $|z|^2=RQ$ for the local pair. By the equality conditions of Theorem~\ref{thm:align}, this requires equal ratios of second to first magnitude and equal relative signs when these ratios are positive; if both ratios are zero, the second vector is locally zero and the condition also holds. Merging such coordinates preserves their common ratio and relative sign. Under the elimination policy that leaves an already-zero eliminated reference component unchanged, a second-vector-only coordinate cannot be eliminated from both vectors, nor can merging it into a positive reference coordinate eliminate its contribution to the residual norm. Therefore the minimum number of nonzero retained slots under this strict requirement is the number of distinct (relative sign, magnitude ratio) classes on the positive reference support, plus the number of second-vector-only coordinates. A zero ratio is assigned relative label zero, and doubly zero coordinates impose no requirement. Conversely, we can merge each class into one slot without a residual or metric loss and retain each second-vector-only coordinate; extra retained slots, if necessary, can be obtained by stopping within a class or retaining zero coordinates.

This screen does not exhaust all schedules whose final joint support has cardinality at most two if residuals in eliminated slots are permitted. For example, use neutral coordinates $u=(1,0,1,1)$ and $v=(1,0,2,3)$, interpreted as multisign numbers of sign $1$ when nonzero. There are three positive-reference ratio classes. Merging coordinates $1,4$ leaves a second-vector residual of magnitude $\sqrt2$ at coordinate $4$ and a pivot of ratio $2$; merging coordinates $1,3$ then has zero residual. The final joint support is $\{1,4\}$, although the retained slots are $1,2$. Both merges preserve the metric. Thus the count 8,909 is for strict literal elimination, not a count of all possible two-coordinate supports and not a numerical replay of rotations. This distinction also separates literal elimination from the two-root grouping criterion and from the unrestricted pair-dependent reconstruction of Section~\ref{sec:admissible}.

\subsection{Admissible-spectrum cardinality and canonical retention}
Of the 17,523 completed sampled spectra in the fold campaign, 14,704 (83.91\%) have one admissible value and 2,819 (16.09\%) have more than one. All full-spectrum values are admissible in 16,395 pairs (93.56\%); the filter excludes at least one value in 1,128 pairs (6.44\%). We do not assign the 477 incomplete spectra to either category. Without assumptions on the incomplete cases, the singleton fraction over all 18,000 pairs is bounded by $14{,}704/18{,}000$ and $(14{,}704+477)/18{,}000$ (81.69\%--84.34\%). The enumeration budget may affect the completed-spectrum fractions. Geometric admissibility restricts the products without guaranteeing uniqueness.

The direct fold retains every admissible canonical product: 17,944 of 18,000 sampled pairs (99.69\%). The successive fold retains 17,942 (99.68\%); the two folds agree for 17,998 pairs.

\subsection{Resolution of conjugation failures and sequential disagreements}\label{sec:audit}
The direct fold satisfies scalar conjugation in 17,956 of the 18,000 sampled pairs. The 44 failures all occur on self-conjugate contribution multisets. The independent exact audit confirms that in 32 of these sampled pairs the contribution multiset has no fixed admissible value. They are instances of the obstruction for contribution-based selectors characterized in Proposition~\ref{prop:fixed}, rather than failures of conservative reconstruction. The remaining 12 sampled pairs have fixed admissible values: ten admit zero and two (with $s=4$) admit sign $3$ of unit magnitude. In each of these 12 cases, the audit also finds a prefix-admissible witness for a fixed value.

\begin{table}[htbp]
\centering\small
\caption{Selection and conjugation on the 18,000 sampled pairs. The symmetry-aware policy returns a set in the 32 cases for which a conjugation-equivariant scalar depending only on the contribution multiset is impossible.}\label{tab:selectionresults}
\begin{tabular}{lrr}
\hline
Outcome & Direct fold & Symmetry-aware selection \\ \hline
Singleton satisfying conjugation & 17,956 & 17,968 \\
Singleton violating conjugation & 44 & 0 \\
Certified structurally ambiguous set & 0 & 32 \\
Unresolved & 0 & 0 \\
Admissible canonical product retained & 17,944 & 17,944 \\ \hline
\end{tabular}
\end{table}
In Table~\ref{tab:selectionresults}, we obtain a singleton in 17,968 cases (99.82\%) and a conjugation-closed admissible set in 32 cases (0.18\%). The outcomes for all 44 direct-fold conjugation failures agree with the independent exact oracle. No case reaches the selection budget in this campaign. All 18,027 cases, including diagnostics, pass witness, certificate, coordinate and symmetry checks. Across this full design, 17,993 cases return a singleton and 34 return a structurally ambiguous set; the two additional ambiguous cases are diagnostics. The selector preserves conjugation in both singleton and set-valued outputs and retains all 17,944 admissible canonical products in the stratified sample.

Among the 32 ambiguous sampled pairs, regenerating the original inputs and comparing the exact multisets $\mathcal B(u,v)$ and $\mathcal B(v,u)$ identifies 18 pairs equivalent to their reversals under the specified transformations and 14 pairs not equivalent to their reversals. The two additional ambiguous diagnostics are also equivalent to their reversals. Thus 18 of the 32 sampled cases certify the obstruction even for rules using the full pair under simultaneous permutation invariance, common coordinate sign-shift invariance and conjugation equivariance; the remaining 14 certify it for the contribution-based policy.

For both pairs where direct and successive folds disagree, the direct product is zero. We find alternative prefix-admissible orders yielding zero. Table~\ref{tab:witness} gives the relative signs of the nonzero unit contributions, omitting zero leaves. We first cancel the sign-$3$ block with the neutral block, then cancel the sign-$4$ and sign-$2$ blocks. Although the latter cancellation is not a lossless one-root merge, each prefix satisfies \eqref{eq:admissibility} and its reconstruction keeps the metric score through two contributions.
\begin{table}[htbp]
\centering\small
\caption{Alternative successive witnesses for the two disagreements ($s=4$, $k=12$). Each sign label denotes a unit contribution.}\label{tab:witness}
\begin{tabular}{@{}p{.34\linewidth}ccp{.32\linewidth}@{}}
\hline
Seed & $M$ & Successive fold & Alternative order \\ \hline
\texttt{5479054591}\allowbreak\texttt{533438958} & $-8$ & $\ms{4}{4}$ & $3,3,1,1,4,4,4,4,2,2,2,2$ \\
\texttt{6636195124}\allowbreak\texttt{138803864} & $-4$ & $\ms{4}{2}$ & $3,1,4,4,2,2$ \\ \hline
\end{tabular}
\end{table}
The prescribed-product prefix search in C++ recovers both orders. In the selection campaign we obtain valid prefix witnesses for all 18,063 returned values across the 18,027 pairs (18,034 across the stratified pairs alone, counting each alternative of a nonsingleton set separately). Example~\ref{ex:comb} gives a contrasting theoretical case in which no sequential witness exists.

In the independent finite enumeration, all 1,875 configurations satisfy the spectral and symmetry conditions, all 2,896 admissible values satisfy the certificate equations, and all 5,625 forest checks agree with \eqref{eq:forest}. In that restricted grid, every admissible value has a prefix-admissible order. The example using magnitude $3$ in Section~\ref{sec:policy} shows why the latter observation cannot be extended to all inputs. Separately, all 1,872 nonempty configurations pass the C++ symmetry-aware selection checks against the independent oracle. Explicit tests distinguish an exhausted spectrum or prefix-search budget from a completed search establishing an obstruction.

\subsection{Oriented orthogonality versus metric orthogonality}
\begin{table}[htbp]
\centering\small
\caption{Orthogonality counts over the 18,000 sampled pairs. The overlapping-support subset excludes the 7,041 pairs with no nonzero elementary contribution.}\label{tab:orth}
\begin{tabular}{lrr}
\hline
Criterion & All & Overlapping support \\ \hline
Metric polarization $M=0$ & 7,216 & 175 \\
Exact canonical oriented zero & 7,569 & 528 \\
Direct conservative fold zero & 7,574 & 533 \\
Symmetry-aware singleton zero & 7,584 & 543 \\
\hline
Pairs in denominator & 18,000 & 10,959 \\ \hline
\end{tabular}
\end{table}
The direct fold keeps the 7,569 canonical zeros and adds five more. Corollary~\ref{cor:zero} guarantees retention of canonical zeros. The symmetry-aware procedure retains all direct-fold zeros (a zero fallback is conjugation-fixed) and adds ten further zeros by resolving self-conjugate configurations. Thus it identifies 7,584 pairs with a singleton zero, including 543 pairs with nonzero common support. The 32 structurally ambiguous selections contain no zero. Of the 10,959 overlapping-support pairs, the metric score identifies 175 zeros (1.60\%), the direct fold 533 (4.86\%), and the symmetry-aware selection 543 (4.95\%). Because metric zeros have singleton admissible spectrum, all 175 overlapping-support metric zeros are retained; the last criterion therefore identifies 368 further oriented zeros with nonzero metric polarization. These counts compare the geometric relations induced by the respective definitions.

\begin{figure}[htbp]
\centering
\includegraphics[width=.95\linewidth]{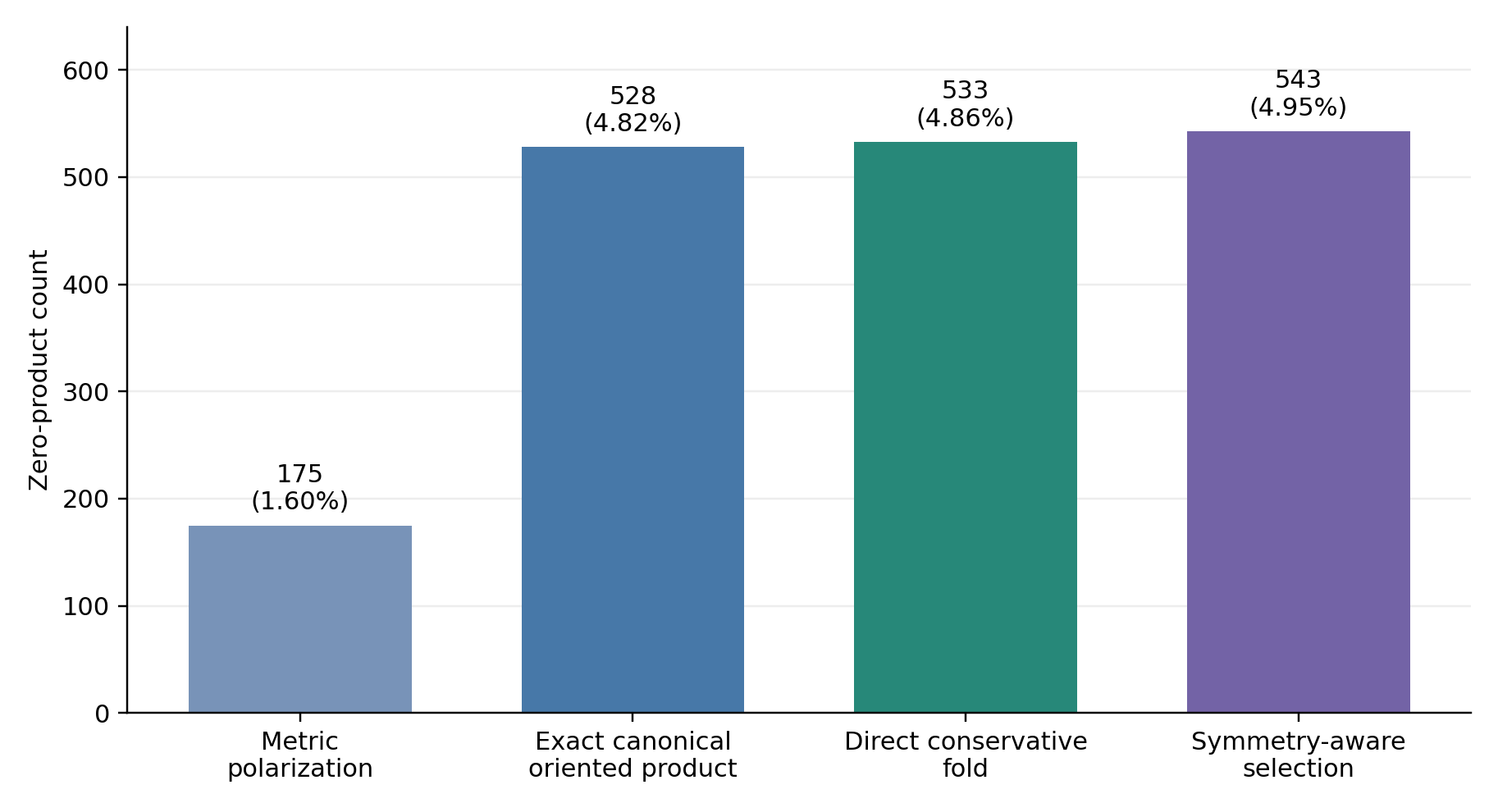}
\caption{Counts of zero products on the 10,959 sampled pairs with nonzero common support. The comparison separates the real metric relation, canonical oriented zero, direct fold and symmetry-aware selection.}\label{fig:orthcounts}
\end{figure}

For the 17,523 completed sampled spectra, 7,721 contain zero and 7,426 contain only zero after the admissibility filter. In the other 295 cases that contain zero, the oriented orthogonality relation depends on the choice of product. Metric zeros are necessarily universal conservative zeros by Corollary~\ref{cor:zero}. Figure~\ref{fig:orthcounts} isolates cancellation-based zeros by excluding the 7,041 pairs with disjoint supports.

\subsection{Precision and computational cost}
For the direct and successive fold reconstructions of all 18,027 input pairs in the fold campaign, the maximum normalized squared-norm errors for the two vectors are approximately $2.68\times10^{-1387}$ and $2.82\times10^{-1387}$. The maximum normalized errors for squared distance and oriented product are $2.76\times10^{-1387}$ and $7.04\times10^{-1388}$, respectively. For nonzero products and squared distances, the maximum relative errors are $3.75\times10^{-1385}$ and $3.54\times10^{-1372}$. These values correspond to 4608-bit reconstruction precision. All pass the numerical acceptance threshold; the symmetry-aware selection also passes the threshold for every returned representative. In the direct-fold export check, conversion to binary64 is available for 18,025 cases and rejected for two underflow diagnostics. In the nearly aligned diagnostic case, the rounded export has a relative squared-distance error of approximately 0.5 even though the error at extended precision is very small. We retain the exact certificate separately from the rounded export.

All 1,620 timed calls finish without an exception, with no duplicate method--configuration records. The benchmark logs elapsed time and exception status, not the returned selection status or certificate validity; those checks are part of the separate correctness campaigns. Regenerating the 180 seeded inputs and classifying their exact contribution multisets yields 149 input pairs with a non-self-conjugate multiset and 31 with only conjugation-fixed contributions. All therefore admit the constructive branch without exceptional enumeration. The timings do not measure the cost of resolving structural ambiguity.

\begin{figure}[htbp]
\centering
\includegraphics[width=.98\linewidth]{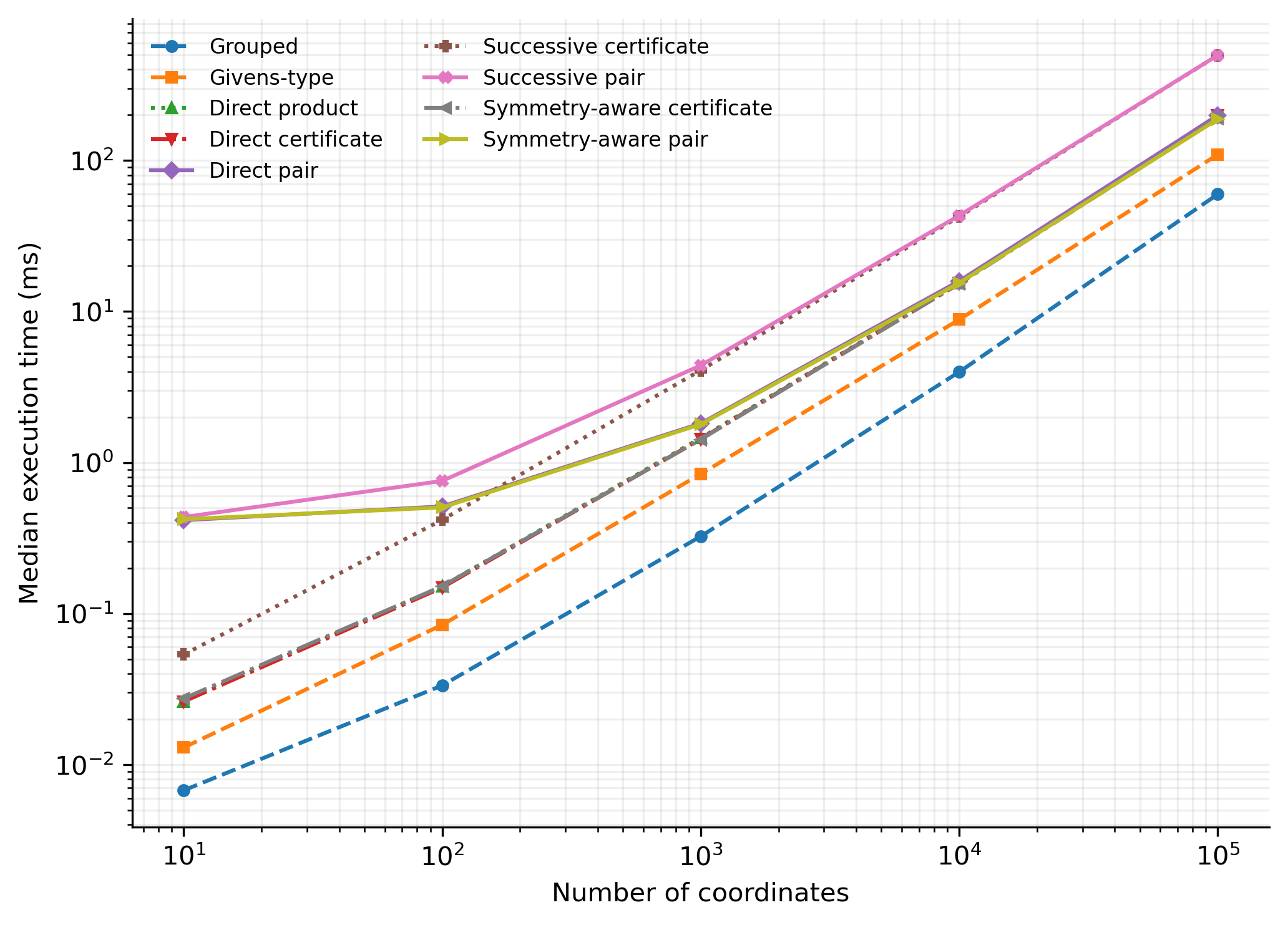}
\caption{Median execution times of the nine benchmark methods. Both axes use logarithmic scales. The methods differ in their geometric guarantees; certificate and pair timings refer to distinct operations.}\label{fig:benchmark}
\end{figure}

Tables~\ref{tab:times} and \ref{tab:timespairs} report median execution times by dimension, pooling sign counts, zero probabilities and repetitions. Figure~\ref{fig:benchmark} shows the growth of the execution times for all nine methods. At $10^5$ coordinates, the Givens-type fold takes approximately 109 ms but does not guarantee distance conservation. The direct and successive conservative reconstructions take 198 and 496 ms, respectively. The symmetry-aware certificate takes 189 ms, and reconstruction with the same policy takes 188 ms. The pooled medians for symmetry-aware reconstruction and direct reconstruction are close in this benchmark; their difference does not establish negligible per-pair overhead or statistical equivalence. Separate timings can yield a higher certificate median than reconstruction median without implying negative reconstruction cost.

For a paired descriptive comparison, we divide the symmetry-aware pair time by the direct pair time for each identical seeded input pair. At $10^5$ coordinates the median of these 36 ratios is 0.955 (interquartile range 0.929--0.973; range 0.888--1.270), and the symmetry-aware call is faster on 35 of 36 input pairs. Across dimensions $10,10^2,10^3,10^4,10^5$, the respective median paired ratios are 1.004, 0.993, 0.992, 0.985 and 0.955, with 17, 21, 21, 26 and 35 faster calls out of 36. These paired results do not establish universal speed superiority or statistical equivalence.
\begin{table}[htbp]
\centering\small
\caption{Median execution time (ms) for the grouped fold, Givens-type fold and exact direct product.}\label{tab:times}
\begin{tabular}{rrrr}
\hline
$k$ & Grouped & Givens-type & Direct product \\ \hline
10 & 0.007 & 0.013 & 0.026 \\
100 & 0.033 & 0.084 & 0.152 \\
1,000 & 0.324 & 0.840 & 1.451 \\
10,000 & 3.975 & 8.830 & 15.429 \\
100,000 & 59.642 & 109.217 & 197.429 \\ \hline
\end{tabular}
\end{table}
\begin{table}[htbp]
\centering\small
\caption{Median execution time (ms) for conservative certificates and reconstructed pairs. Each method has 36 timings per dimensionality.}\label{tab:timespairs}
\resizebox{\linewidth}{!}{%
\begin{tabular}{rrrrrrr}
\hline
& \multicolumn{2}{c}{Direct fold} & \multicolumn{2}{c}{Successive fold} & \multicolumn{2}{c}{Symmetry-aware selection} \\
$k$ & Certificate & Pair & Certificate & Pair & Certificate & Pair \\ \hline
10 & 0.026 & 0.415 & 0.054 & 0.436 & 0.027 & 0.421 \\
100 & 0.149 & 0.512 & 0.418 & 0.755 & 0.152 & 0.505 \\
1,000 & 1.431 & 1.814 & 4.082 & 4.392 & 1.421 & 1.791 \\
10,000 & 15.337 & 15.897 & 42.424 & 43.117 & 15.280 & 15.433 \\
100,000 & 198.548 & 198.011 & 496.122 & 496.175 & 189.110 & 187.737 \\ \hline
\end{tabular}}
\end{table}
For $10^5$ coordinates, the median direct reconstruction time is 271.15 ms without zero coordinates and 119.51 ms with nominal zero probability 0.5. For symmetry-aware reconstruction, the corresponding medians are 252.95 and 115.22 ms. These medians indicate lower reconstruction cost at higher nominal zero probability in this design. Section~\ref{sec:algorithms} discusses enumeration and prefix-search complexity.

\section{Selecting a dot product for multisign vector geometries}\label{sec:answer}
Table~\ref{tab:decision} compares the mathematical guarantees of the alternatives. The fixed-order product retains the same labelled tree under pair reversal; the canonical product uses conjugation-aware grouping. The table covers the exact definitions for $s\geq2$, $k\geq2$; a ``no'' means the property need not hold for all inputs. Finite-precision grouped and Givens-type implementations need not satisfy these exact guarantees.
\begin{table}[htbp]
\centering\small
\caption{Comparison of alternatives. P: simultaneous permutation invariance; C: conjugation (ordinary symmetry for the metric score); O: agreement with $D_2$ for $k=2$ (as a singleton for set outputs); G: every reported oriented value admits a conservative 2D realization; S: independent multisign scalar covariance. A dash means not an oriented multisign output.}\label{tab:decision}
\begin{tabular}{lccccc}
\hline
Alternative & P & C & O & G & S \\ \hline
Metric score $M$ & yes & yes & no & -- & -- \\
Fixed-order oriented product & no & yes & yes & no & yes \\
Canonical oriented product & yes & yes & yes & no & no \\
Full spectrum $\Dg_s$ & yes & yes & yes & no & yes \\
Direct conservative fold & yes & no & yes & yes & no \\
Successive conservative fold & yes & no & yes & yes & no \\
Symmetry-aware selection$^*$ & yes & yes & yes & yes & no \\
Admissible spectrum $\GG_s$ & yes & yes & yes & yes & no \\ \hline
\end{tabular}
\end{table}
All oriented alternatives recover the classical dot product if $s=2$, with a singleton in the set-valued case. For the symmetry-aware selection (marked by $^*$), the guarantees refer to resolved outputs: the result may be a singleton or a nonsingleton, and finite search budgets may lead to an unresolved status. For $s>2$, these are oriented products on a nonassociative additive structure rather than classical bilinear inner products. Every resolved oriented output satisfies the self-product property and \eqref{eq:bound} in exact arithmetic.

 The counterexample in Theorem~\ref{thm:obstruction} also gives a conjugation failure of the direct and successive scalar folds: the neutral-first fallback chooses one of the two non-fixed signs on a self-conjugate input. For $s=3$, its three distinct unit contributions can leave any of the three signs, depending on grouping; this witnesses the failure of permutation invariance for a fixed-order evaluation and of geometric admissibility for the unrestricted spectrum. A fixed order can leave the neutral unit, as can the canonical order, which cancels the conjugate pair first. That neutral result is inadmissible for $M=-1$. On the same input, the symmetry-aware selection returns the two nonneutral units, which are not invariant under multiplication by sign $2$. Proposition~\ref{prop:covfail} gives the corresponding failure of independent sign covariance for the scalar alternatives required to be permutation-invariant.

Positive-real scaling holds for the spectra and the deterministic selectors in exact arithmetic, since common positive scaling preserves the lexicographic comparisons, conjugate matching, prefix tests and admissibility tests. This is not a claim of covariance after rounding scaled inputs to binary64. For the prescribed polarization identity $d_\Sigma^2=R+Q-2M$, the real value $M$ is uniquely determined and sufficient together with the norms; other encodings of the distance are not excluded. If the goal is to retain every attainable oriented product that admits a conservative representative, $\GG_s$ is uniquely maximal by inclusion.

\subsection{Other geometrical models}
Other geometries lead to different dot products. For example, map a scalar of magnitude $p$ and sign $d$ to $p$ times the $d$th one-hot basis vector. The Euclidean dot product then depends only on equal-sign contributions; the distance between unequal signs becomes $\sqrt{p^2+q^2}$ rather than $p+q$. Alternatively, map each sign $d$ to the complex phase $\exp(2\pi i(d-1)/s)$ and use a Hermitian product. This gives associative aggregation, permutation invariance, conjugation symmetry and cyclic phase covariance. For $s>2$, this embedding does not recover the branch distance for all pairs or the multisign cancellation rule. With three signs the distance between two different unit phases is $\sqrt3$, not $2$. For $u,w$ in Example~\ref{ex:naive}, the Hermitian product is $-1$, whereas the multisign oriented product is zero. These alternatives may be appropriate for Euclidean or complex geometries; for $s>2$ neither preserves the specified branch metric globally. The complex model does recover the real case for $s=2$. The comparison here is analytical, not a benchmark of their running times.

The failure of global Hilbert embeddability established in Section~\ref{sec:prelim} is consistent with these examples. The metric alone cannot determine the cyclic orientation of the signs. To see this, we may permute two nonneutral labels in just the second coordinate of the pair $u,w$ in Example~\ref{ex:naive}. This changes it into a pair of oriented opposites without changing the norms or the distance. Thus the oriented definition cannot be invariant under every isometry of the unlabelled product of spiders. Instead, common cyclic sign shifts preserve the relative signs used by our construction. Treating other sign permutations as geometric equivalences requires a separate orientation model.

\subsection{Recommendation and decision procedure}
We recommend that a geometric application specify its requirements before choosing an operation:
\begin{enumerate}
\item If the goal is only a metric comparison or a real distance-derived similarity, use $M$. Do not interpret its negative extreme as uniquely identifying oriented opposition.
\item If the goal is to preserve all grouping alternatives and independent cyclic scalar covariance, use the full spectrum $\Dg_s$, recognizing that some outcomes cannot preserve the original metric in two coordinates.
\item For oriented geometry with conservative two-coordinate representation, use $\GG_s$. Retain $M$ (and the individual norms) alongside the spectrum when the original metric must be recoverable. This is the mathematically maximal option under the criteria stated in this work.
\item If we need a symmetry-compatible product and a corresponding representative, use the symmetry-aware selection procedure, allowing multiple products when no compatible scalar choice exists on the contribution-multiset orbit. It preserves the canonical product whenever it is admissible, uses a constructive fold when possible, and searches for a conjugation-fixed value when necessary. In the structurally ambiguous case the output is a set, not an arbitrarily selected scalar. If the computational search is incomplete, the caller
must treat the result as unresolved.
\item If successive local reduction is required, use a prefix-admissible witness. Neutral-first guarantees existence; a search can retain preferred final values in additional cases, but arbitrary admissible values need not have such a sequential witness.
\end{enumerate}
Under the stated conservation criteria, $\GG_s$ is the reference set of attainable products, and symmetry-aware selection is a computational policy for selecting from that set. It need not enumerate or return the entire spectrum on resolved singleton cases.

\subsection{Scope and limitations}
Our constructions preserve pairwise invariants, not all coordinatewise relative signs or relations with third vectors. They do not provide a simultaneous embedding of a vector family. Oriented orthogonality and opposition depend on cyclic labelling, not solely on the unlabelled CAT(0) metric. The results do not establish a linear independence theory, a universal angle, or downstream predictive utility. Maximality refers to the stipulated attainable products and conservation criteria; representatives need not be unique.

The experiments use synthetic inputs, with finite sign counts, dimensions and magnitude distributions. Full-spectrum enumeration and prescribed-product prefix search can be combinatorial; the fast constructive branch does not give a polynomial worst-case guarantee for the complete symmetry-aware selector. The reported cardinality statistics are conditional on completed enumeration, and the benchmark medians are descriptive rather than inferential. The benchmark measures the constructive branch, not exceptional enumeration or structural ambiguity. Exact certificates apply to stored dyadic inputs; finite-precision coordinates approximate the representatives. The tests complement the mathematical proofs but do not replace them.

\section{Conclusions}\label{sec:conclusion}
Sign division distinguishes oriented opposition from orthogonality in two coordinates even when metric polarization assigns both relations the same score. We verified three geometric axioms, characterized alignment and equal-norm orthogonality, and established the two-coordinate orthogonal capacity $s$.

We derived necessary and sufficient criteria for lossless grouping and geometric admissibility. By redistributing magnitudes, we proved that every pair in at least two coordinates admits a conservative representative preserving both norms, distance and an attainable oriented product. The successive construction requires no full-spectrum enumeration.

The admissible spectrum retains all attainable products satisfying these conservation requirements and preserves existential orthogonality. We characterized when a contribution-based scalar selection can respect conjugation, distinguished this obstruction from that for full-pair selectors, and developed a certified policy returning singletons or sets.

The symmetry-aware selector passed certificate, numerical reconstruction and selected-value symmetry checks on all 18,027 test pairs. In the stratified sample, it returned a singleton in
99.82\% of cases, retained 99.69\% of canonical products,
and identified 368 additional oriented zeros relative
to metric polarization on overlapping supports. At $10^5$ coordinates, constructive selection with reconstruction took a median of 188 ms.

Intersecting algebraic attainability with geometric admissibility therefore provides a pairwise framework for studying oriented products and distance through conservative two-coordinate representations.

\section*{Declarations}

\subsection*{CRediT authorship contribution statement}
\noindent\textbf{Sebastián Aliaga-Rojas}: Conceptualization, Methodology, Software, Investigation, Writing -- original draft, Writing -- review \& editing.\\
\textbf{Mario Inostroza-Ponta}: Supervision.

\subsection*{Funding}
ANID, Chile, supported this work through
Doctoral Scholarship No. 2961-2022 (S. Aliaga-Rojas)
and Anillo Project ACT250038 (M. Inostroza-Ponta).
The funding bodies had no role in the study design,
data collection, analysis, interpretation of results,
manuscript preparation, or decision to submit the
article for publication. The Coordenação de Aperfeiçoamento de Pessoal de Nível Superior (CAPES),
Brazil, also partially funded this study [Finance Code 001].

\subsection*{Declaration of competing interests}
The authors declare no competing interests.

\subsection*{Declaration of generative AI and AI-assisted technologies in the manuscript preparation process}

The authors used ChatGPT (OpenAI) and NotebookLM (Google) for language editing, manuscript organization and literature synthesis, and ChatGPT for assistance with experimental code. They reviewed, verified and edited the AI-assisted content as needed and take full responsibility for the manuscript.

\subsection*{Data and code availability}
The evaluation uses synthetic vectors generated by the seeded
protocol in Section~\ref{sec:design}. The C++ implementation,
Python bindings, reproduction scripts, and independent verification
oracles are available at
\url{https://github.com/sebaliaga/MSdotProduct}
and archived as version v1.0.0 in Zenodo
(\url{https://doi.org/10.5281/zenodo.25027333}).
The repository documentation provides the build instructions,
software environment, experimental configurations, random seeds,
and execution commands required to regenerate the input data,
reproduce the reported deterministic results, and regenerate the
tables and figures presented in this work. Execution times may vary
with the computing environment.

\appendix

\section{Derivation of the magnitude reconstruction formulas}
\label{app:magnitude-reconstruction}

We derive the reconstruction formulas in
Lemma~\ref{lem:magnitudes} from the system
\begin{equation*}
    p^2+q^2=R,\qquad r^2+t^2=Q,\qquad
    pr=A,\qquad qt=B.
\end{equation*}
We consider the nondegenerate case $R,Q>0$ with
$p,t>0$. Lemma~\ref{lem:magnitudes} handles the
remaining boundary cases.

\subsection{Derivation of \texorpdfstring{$p^2$}{p squared}}

From $pr=A$ and $r^2+t^2=Q$, we obtain
\begin{equation*}
    r=\frac{A}{p},
    \qquad
    t^2=Q-\frac{A^2}{p^2}.
\end{equation*}
Similarly, $p^2+q^2=R$ gives
\begin{equation*}
    q^2=R-p^2.
\end{equation*}
Substituting these expressions into $q^2t^2=B^2$ yields
\begin{equation*}
    (R-p^2)\left(Q-\frac{A^2}{p^2}\right)=B^2.
\end{equation*}
Multiplying by $p^2$ and rearranging, we obtain
\begin{equation*}
    Qp^4-(RQ+A^2-B^2)p^2+RA^2=0.
\end{equation*}
Setting $x=p^2$ gives the quadratic equation
\begin{equation*}
    Qx^2-(RQ+A^2-B^2)x+RA^2=0.
\end{equation*}
Its discriminant is
\begin{align*}
    \Delta
    &=(RQ+A^2-B^2)^2-4RQA^2\\
    &=(RQ)^2-2RQ(A^2+B^2)+(A^2-B^2)^2\\
    &=(RQ-A^2-B^2)^2-4A^2B^2\\
    &=(RQ-(A+B)^2)(RQ-(A-B)^2).
\end{align*}
Selecting the larger root yields
\begin{equation*}
    p^2=
    \frac{RQ+A^2-B^2+\sqrt{\Delta}}{2Q},
\end{equation*}
which recovers \eqref{eq:p2}.

\subsection{Derivation of \texorpdfstring{$t^2$}{t squared}}

From $qt=B$ and $p^2+q^2=R$, we obtain
\begin{equation*}
    q=\frac{B}{t},
    \qquad
    p^2=R-\frac{B^2}{t^2}.
\end{equation*}
Similarly, $r^2+t^2=Q$ gives
\begin{equation*}
    r^2=Q-t^2.
\end{equation*}
Substituting these expressions into $p^2r^2=A^2$ yields
\begin{equation*}
    \left(R-\frac{B^2}{t^2}\right)(Q-t^2)=A^2.
\end{equation*}
Multiplying by $t^2$ and rearranging, we obtain
\begin{equation*}
    Rt^4-(RQ-A^2+B^2)t^2+QB^2=0.
\end{equation*}
Setting $y=t^2$ gives the quadratic equation
\begin{equation*}
    Ry^2-(RQ-A^2+B^2)y+QB^2=0.
\end{equation*}
Its discriminant coincides with \eqref{eq:delta}, since
\begin{align*}
    &(RQ-A^2+B^2)^2-4RQB^2\\
    &\qquad=(RQ-(A+B)^2)(RQ-(A-B)^2)\\
    &\qquad=\Delta.
\end{align*}
Selecting the larger root yields
\begin{equation*}
    t^2=
    \frac{RQ-A^2+B^2+\sqrt{\Delta}}{2R},
\end{equation*}
which recovers \eqref{eq:t2}.

\subsection{Reconstruction of the remaining magnitudes}

Taking the nonnegative square roots of $p^2$ and $t^2$,
we reconstruct the remaining magnitudes directly as
\begin{equation*}
    r=\frac{A}{p},
    \qquad
    q=\frac{B}{t}.
\end{equation*}
Lemma~\ref{lem:magnitudes} establishes that these choices
satisfy all four constraints simultaneously. Consequently,
the reconstruction preserves both squared norms while
realizing the prescribed contribution magnitudes $A$ and $B$.

\section*{Acknowledgments}\label{sec:thanks}
We thank Professor Márcio Dorn and the Structural
Bioinformatics and Computational Biology Laboratory (SBCB)
at the Institute of Informatics, Federal University of
Rio Grande do Sul, for hosting S. Aliaga-Rojas during
his doctoral research stay, where he developed part
of this work.

\bibliographystyle{spmpsci}
\bibliography{bibliography}

\end{document}